%% file: main.tex
\documentclass[11pt,a4paper]{article}
\usepackage[utf8]{inputenc}
\usepackage[T1]{fontenc}
\usepackage{lmodern}
\usepackage{amsmath,amssymb,amsthm}
\usepackage[a4paper,margin=28mm]{geometry}
\usepackage{microtype,booktabs,graphicx,tikz,needspace}
\usetikzlibrary{calc,arrows.meta,positioning}
\definecolor{ink}{HTML}{143F60}
\definecolor{sea}{HTML}{006964}
\PassOptionsToPackage{hyphens}{url}
\usepackage[hidelinks,
 pdftitle={Conway's thrackle conjecture: an upper bound of 6n/5},
 pdfauthor={Ivan Filkovi\'c}]{hyperref}
\theoremstyle{plain}
\newtheorem{theorem}{Theorem}[section]
\newtheorem{lemma}[theorem]{Lemma}
\newtheorem{proposition}[theorem]{Proposition}
\theoremstyle{definition}
\newtheorem{definition}[theorem]{Definition}
\newtheorem*{condT}{Condition (T)}
\newtheorem*{condK}{Condition (K)}
\theoremstyle{remark}

\newcommand{\DB}{\operatorname{DB}}
\newcommand{\figeight}[2]{C_{#1}\vee C_{#2}}
\newcommand{\sgn}{\operatorname{sgn}}
\newcommand{\FF}{\mathbb{F}_2}
\newcommand{\rot}{\operatorname{rot}}
\newcommand{\arxiv}[1]{\href{https://arxiv.org/abs/#1}{arXiv:#1}}
\newcommand{\doi}[1]{\href{https://doi.org/#1}{doi:#1}}
\title{Conway's thrackle conjecture:\\ an upper bound of $6n/5$}
\author{Ivan Filkovi\'c\\{\small\href{https://trivial.si}{trivial.si}}}
\date{20 December 2026\\[0.8em]{\normalsize\itshape for Maksim and Vida}}

\begin{document}
\maketitle

\begin{abstract}
A thrackle is a drawing of a graph in the plane in which every two edges
meet exactly once, either at a common endpoint or at a proper crossing.
Conway conjectured that a thrackleable graph has at most as many edges
as vertices. We prove with computer assistance that two even cycles
sharing a single vertex cannot be thrackled if the sum of their lengths
is at most $22$. Beyond the earlier verification of Conway's conjecture
through $16$ vertices, this requires excluding eight figure-eights on
$17$, $19$ and $21$ vertices. We encode necessary conditions on their
crossing patterns as Boolean formulae and check LRAT refutations with a
streaming checker whose soundness, together with that of the encoder, is
formalized in Lean~4; the checks themselves run as compiled code.
Woodall's path doubling then restricts how short faces of the parity
embedding can meet and how closely they can lie. A face-only discharging
argument yields $m\le\lfloor 6(n-1)/5\rfloor$ for every thrackleable
graph with $n\ge6$ vertices and $m$ edges, and
$m\le\lfloor 6(n-2)/5\rfloor$ for bipartite thrackleable graphs with
$n\ge12$. The leading coefficient $6/5$ improves on the recently
reported $29/24$ and is best possible for the face inequalities used in
the proof.
\end{abstract}

\section{Introduction}

A \emph{drawing} of a finite simple graph represents its vertices by
distinct points of the plane and its edges by simple arcs joining their
endpoints, with the interior of each edge avoiding every vertex. A
drawing is a \emph{thrackle} if adjacent edges meet only at their common
endpoint and any two independent edges meet at a single point, where
their interiors cross properly; a graph admitting such a drawing is
\emph{thrackleable}. Throughout, $n$ and $m$ denote the numbers of
vertices and edges of a graph. Conway conjectured that $m\le n$ for
every thrackleable graph \cite{Woodall}.

The parity methods of Lov\'asz, Pach and Szegedy \cite{LPS} and Cairns
and Nikolayevsky \cite{CN2000,CN2009} relate thrackles to embeddings on
surfaces and yielded the bounds $m\le 2n-3$ and
$m\le\frac{3}{2}(n-1)$, respectively. Combining these embeddings with
computer-assisted exclusions of small graphs and discharging, Fulek and
Pach \cite{FP} lowered the leading coefficient to $167/117$, followed by
Goddyn and Xu \cite{GX} ($7/5$), Fulek and Pach \cite{FP19} ($337/241$)
and Xu \cite{Xu} ($1.393$). More recently, a sequence of preprints
pushed the coefficient further: Scoppetto \cite{Scoppetto} obtained
$1.385$, Simon \cite{Simon} and Tomar \cite{Tomar} independently
reached $4/3$, our earlier paper \cite{Fil} verified Conway's conjecture
through $16$ vertices to obtain $5/4$ (a bound also reported by Xiang
\cite{Xiang}), Song \cite{Song} obtained $87/70$ by counting decagon
pairs, and Correia \cite{Correia} reported $1991/1602$. Subsequent
manuscripts by Daley \cite{Daley}, Gu \cite{Gu} and Houlberg
\cite{Houlberg} lowered the coefficient to $50/41$, $28/23$ and $29/24$,
respectively; for related obstructions and surface density bounds, see
also Lee \cite{Lee} and Iansen \cite{Iansen}.

Write $\figeight{p}{q}$ for the \emph{figure-eight} consisting of two
cycles of lengths $p$ and $q$ sharing a single vertex, whose cycles we
call its \emph{lobes}. Our first theorem collects the finite exclusions
needed in this paper, where part~\textup{(a)} restates the
sixteen-vertex result of \cite{Fil} in the form used below.

\Needspace{15\baselineskip}
\begin{theorem}[computer-assisted]\label{thm:finite}
Let $G$ be a thrackleable graph.
\begin{itemize}
\item[\textup{(a)}] Every connected subgraph of $G$ on at most $16$
vertices contains at most one cycle.
\item[\textup{(b)}] If $p,q\ge6$ are even and $p+q\le22$, then $G$
contains no subgraph isomorphic to $\figeight{p}{q}$.
\end{itemize}
\end{theorem}

\begin{theorem}[computer-assisted]\label{thm:main}
Every thrackleable graph with $n\ge6$ vertices and $m$ edges satisfies
\[
                 m\le\Bigl\lfloor\frac{6(n-1)}5\Bigr\rfloor,
\]
and if the graph is bipartite with $n\ge12$, then
$m\le\lfloor 6(n-2)/5\rfloor$. In particular,
$m\le\lfloor 6n/5\rfloor$ for every $n\ge1$.
\end{theorem}

Theorem~\ref{thm:main} depends on computation only through
Theorem~\ref{thm:finite}. For $n\le16$, part~\textup{(a)} already yields
$m\le n$ by summing over connected components, and beyond this range our
verification is restricted to the eight figure-eights listed in
Table~\ref{tab:eight}. At $n=100$, Theorem~\ref{thm:main} gives at most
$118$ edges (or $117$ in the bipartite case), compared with $123$ and
$122$ in \cite{Fil}, while lowering the leading coefficient from
Houlberg's $29/24$ by $1/120$.

The reason for focusing on figure-eights is illustrated in
Figure~\ref{fig:idea}. Measuring all lengths by number of edges, write
$\Theta(a,b,c)$ for the union of three internally disjoint paths of
lengths $a,b,c$ joining two distinct vertices, and $\DB(p,q,\ell)$ for
two vertex-disjoint cycles of lengths $p$ and $q$ joined by a path of
length $\ell\ge1$ whose interior avoids both cycles. A decagon and a
dodecagon meeting along a single edge form $\Theta(1,9,11)$, whereas two
disjoint decagons joined by an edge form $\DB(10,10,1)$. In either
graph, doubling the distinguished edge and splitting one of its
endpoints produces $\figeight{10}{12}$, so a single exclusion in
Theorem~\ref{thm:finite}(b) eliminates both configurations at once.

\input{idea}

More generally, in a theta graph formed by two even cycles with at least
two edges each outside their shared path, doubling that path yields
lobes of the original cycle lengths, whereas doubling a joining path of
length $\ell$ in a dumbbell adds $2\ell$ to the sum of the lengths. We
give a self-contained piecewise-linear verification of both reductions
in Section~\ref{sec:doubling}, following Woodall \cite{Woodall,FP}. The
single cutoff of $22$ therefore governs both intersections and
distances between short faces. In particular, whereas Houlberg's
shared-edge bounds \cite{Houlberg} permit a $10$-face and a $12$-face to
share an edge, Theorem~\ref{thm:finite}(b) forces them to be
vertex-disjoint, allowing every $12$-face to keep its initial charge of
zero. For a connected graph of minimum degree at least two with $m>n$
and $f$ faces in the parity embedding, this strengthens Houlberg's
inequality $120f-20m\le4(m-n)$ to $120f-20m\le0$, or equivalently
$2m\ge12f$.

The proof of Theorem~\ref{thm:finite} begins with the combinatorial
crossing pattern of a thrackle: its crossing signs, the crossing orders
along edges, and the cyclic rotations at vertices. In
Section~\ref{sec:patterns} we derive the triangle condition~\textup{(T)}
and the cut condition~\textup{(K)} of \cite{Fil} from a common winding-number
argument. Section~\ref{sec:finite} describes the $488$ rotation systems
underlying part~\textup{(a)}, the eight additional figure-eight checks
for part~\textup{(b)} (combining signed cut tests with mod-$2$
intersection parities on four-edge sets), and the proof of
Theorem~\ref{thm:finite}, followed in Section~\ref{sec:trust} by an
explicit audit of the Lean formalization, compiled runs and paper
proofs.

Section~\ref{sec:bound} deduces Theorem~\ref{thm:main} without further
computation and shows that the coefficient $6/5$ is sharp for the
resulting face inequalities, since a once-subdivided hexagonal grid has
no short faces yet attains edge density approaching $6/5$
(Proposition~\ref{prop:sharp}). Finally, Section~\ref{sec:open} compares
the $5/4$ and $6/5$ bounds and poses three questions aimed at moving
beyond average face length twelve.

\input{patterns}

\input{finite}
\input{bound}

\input{open}
\input{replay}

\input{references}
\end{document}

%% file: idea.tex
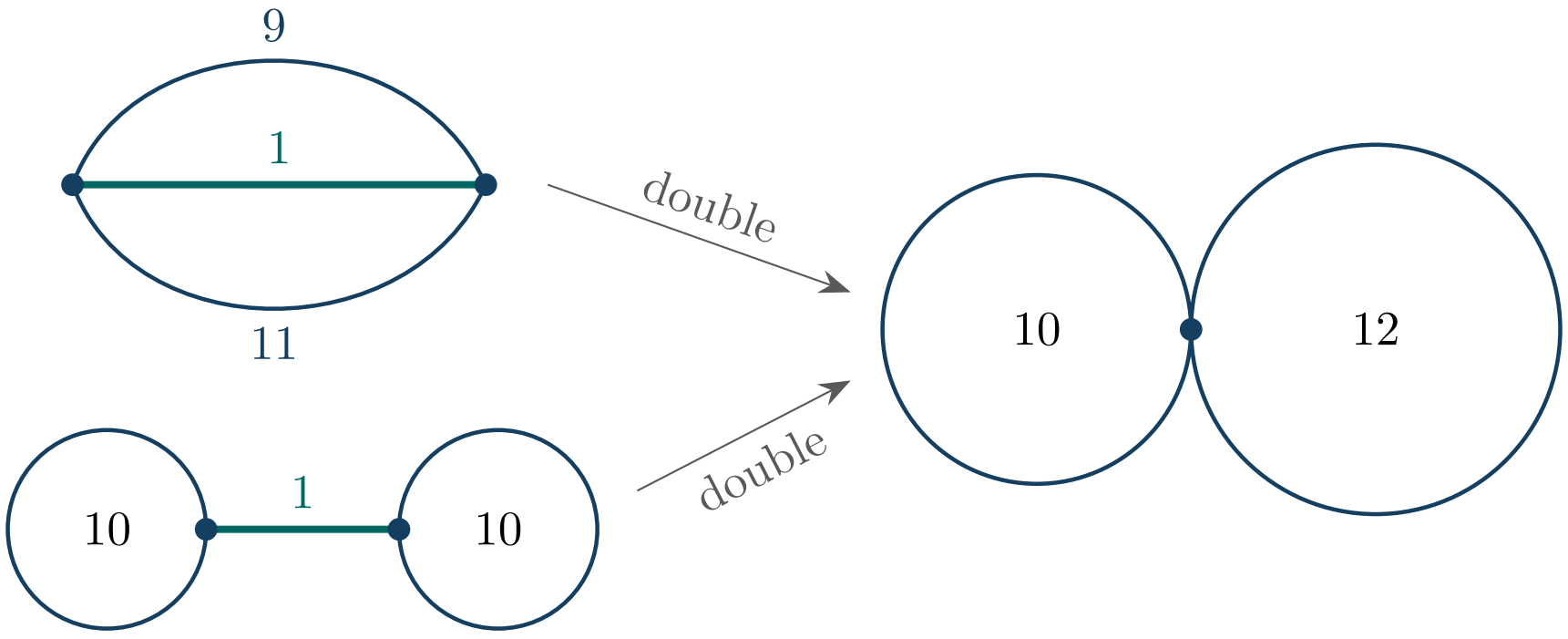
\begin{figure}[ht]
\centering
\begin{tikzpicture}[x=1cm,y=1cm,every node/.style={font=\small},
 edge/.style={line width=.85pt,ink},focus/.style={line width=1.5pt,sea},
 tip/.style={circle,fill=ink,inner sep=1.65pt},arr/.style={-{Stealth[length=2.3mm]},thin,black!65}]
 \draw[edge] (.55,1.05) .. controls (1,2.25) and (3,2.25) .. (3.55,1.05) node[pos=.5,above] {$9$};
 \draw[edge] (.55,1.05) .. controls (1,-.15) and (3,-.15) .. (3.55,1.05) node[pos=.5,below] {$11$};
 \draw[focus] (.55,1.05) -- node[above] {$1$} (3.55,1.05);
 \node[tip] at (.55,1.05) {}; \node[tip] at (3.55,1.05) {};
 \draw[edge] (.8,-1.45) circle (.72) (3.64,-1.45) circle (.72);
 \node at (.8,-1.45) {$10$}; \node at (3.64,-1.45) {$10$};
 \draw[focus] (1.52,-1.45) -- node[above] {$1$} (2.92,-1.45);
 \node[tip] at (1.52,-1.45) {}; \node[tip] at (2.92,-1.45) {};
 \draw[arr] (4,1.05) -- node[above,sloped] {double} (6.2,.27);
 \draw[arr] (4.65,-1.17) -- node[below,sloped] {double} (6.2,-.37);
 \draw[edge] (7.55,0) circle (1.12) (10.01,0) circle (1.34);
 \node[tip] at (8.67,0) {}; \node at (7.55,0) {$10$}; \node at (10.01,0) {$12$};
\end{tikzpicture}
\caption{Doubling the marked edge in either $\Theta(1,9,11)$ or
$\DB(10,10,1)$ gives $\figeight{10}{12}$. Numbers indicate path
or cycle lengths. The diagrams show the abstract graphs.}
\label{fig:idea}
\end{figure}

%% file: patterns.tex
\section{Two conditions on the crossing pattern}\label{sec:patterns}

Both computations in Section~\ref{sec:finite} rely on the two necessary
conditions of \cite{Fil}: a mod-$2$ parity condition for crossings with
a triangle, and an integer signed-crossing identity obtained by cutting
along an edge. We derive both from the same elementary intersection
argument.

\subsection{Drawings and patterns}

Two distinct edges of a graph are \emph{adjacent} if they share an
endpoint and \emph{independent} otherwise; we write $I(e)$ for the set
of edges independent of $e$. At a proper crossing of directed strands
$A$ and $B$, we set $\sgn(A,B)=+1$ if $A$ passes from the left of $B$ to
its right, and $\sgn(A,B)=-1$ otherwise. Equivalently, $\sgn(A,B)=+1$
precisely when $B$ crosses $A$ from right to left.

\begin{lemma}\label{lem:parity}
Two closed polygonal walks in the plane in mutual general position
have algebraic intersection zero, and hence cross an even number of
times.
\end{lemma}
\begin{proof}
Orient both walks and count crossings with sign and multiplicity. Join a
generic auxiliary point to the successive vertices of the first walk.
The oriented boundaries of the resulting triangles sum to that walk,
since every joining segment cancels with its reverse, and the signed
intersection of the second walk with each triangle is zero because
entries and exits pair up. Since only finitely many lines through
vertices or segments of the walks must be avoided, such an auxiliary
point exists.
\end{proof}

We will also use the associated \emph{winding number} (or potential) of
an oriented closed polygonal walk $A$. Fix a base point off $A$ and
count signed crossings with $A$ along a generic polygonal path from the
base point to any point off $A$. By Lemma~\ref{lem:parity}, the count is
independent of the chosen path; it is locally constant off $A$ and
increases by $1$ upon crossing a single strand of $A$ from right to
left.

At a proper crossing of two topological arcs we use a local chart in
which the two strands appear as crossing diameters of a round disk.
Before the following normalization we allow more than two edges to cross
at the same point.

\begin{lemma}\label{lem:normal}
Every thrackleable graph admits a polygonal thrackle in which at most
two edges meet at each crossing and every crossing lies in the interior
of straight segments.
\end{lemma}
\begin{proof}
\emph{Claim.} Two disjoint continuous paths in a closed round disk whose
interiors lie in the open disk cannot join alternating pairs of points
on the boundary circle.

Indeed, the two compact images have positive distance, so we may
approximate each path by a sufficiently fine inscribed polygonal path
preserving its endpoints and disjointness. Extending the four endpoints
radially to a larger concentric circle and joining the two pairs by
circular arcs at distinct radii closes the paths outside the disk with a
single mutual crossing (the inner arc meets exactly one radial segment
of the outer pair). Replacing these arcs by sufficiently fine chords
preserves the single crossing, contradicting Lemma~\ref{lem:parity}.

We now normalize a given thrackle drawing. Mark every vertex and every
crossing point, and choose pairwise disjoint small round disks around
the marked points. Along each incident half-arc leaving a mark, retain
the point of \emph{last} contact with that disk before the next mark,
restricting to a short initial segment. This can be arranged
simultaneously for all marks by excising disjoint initial parameter
intervals around the endpoints of each piece between marks and taking
the disk radii small enough to avoid the compact remainders. At each
crossing point we further take the disk inside the local crossing chart
of every pair meeting there, shrunk if necessary so that the four arms
beyond their last contacts proceed to the chart rim without re-entering
the disk.

By the Claim, the four last contacts of each crossing pair alternate on
the boundary of its disk; otherwise joining each pair by a straight
chord inside the disk and keeping their four tails to the chart rim
would yield disjoint paths joining alternating points in chart
coordinates. Inside each crossing disk we may therefore replace all
passing arcs simultaneously by straight chords: perturb their endpoints
slightly on a concentric smaller circle while preserving cyclic order so
that no three chords are concurrent, and connect across the thin annulus
by disjoint short segments. At each original vertex disk we simply take
straight radii to the centre.

The remaining portions between disks are pairwise disjoint compact arcs
whose interiors lie strictly outside the disks. Replacing each by a
simple polygonal path inside its own disjoint open neighbourhood (using
short outward radii joined via arcs just outside the disk boundaries,
then finitely many chords perturbed to avoid overlaps, with any loops
erased) leaves all incidences unchanged and preserves the cyclic orders
at the original vertices.
\end{proof}

Henceforth we assume every thrackle is in the polygonal general position
of Lemma~\ref{lem:normal}, with each edge directed arbitrarily from its
tail to its head.

\begin{definition}\label{def:pattern}
The \emph{crossing pattern} of a thrackle records the sign
$\sgn(e,f)=-\sgn(f,e)$ of each independent pair of edges, the strict
linear order $<_e$ in which $e$ meets $I(e)$ from tail to head, and the
\emph{rotation} $\rot(u)$, the counterclockwise cyclic order of the
incident edges at each vertex $u$. An \emph{abstract pattern} specifies
these data freely, subject only to antisymmetry of the signs in
$\{+1,-1\}$. We identify each $f\in I(e)$ in $<_e$ with the formal
crossing $e\cap f=f\cap e$, and extend $<_e$ by placing the tail of $e$
first and its head last.
\end{definition}

\input{pentagon}

At the common vertex of a figure-eight we call the rotation
\emph{touching} if the two ends of each lobe are consecutive in the
cyclic order, and \emph{alternating} otherwise.

\begin{lemma}\label{lem:touch}
A thrackled figure-eight with two even lobes has touching rotation.
\end{lemma}
\begin{proof}
If the lobes have even lengths $p$ and $q$, they share $pq-4$ crossings
away from the common vertex. Inside a small disk about that vertex,
reconnect the two ends of each lobe by a chord (Figure~\ref{fig:hub}).
An alternating rotation introduces one additional crossing, making the
total intersection count odd and contradicting Lemma~\ref{lem:parity}.
\end{proof}

\input{hub}

\begin{lemma}\label{lem:c4}
A plane thrackle contains no $4$-cycle.
\end{lemma}
\begin{proof}
Traversing a thrackled $4$-cycle meets its two crossings in alternating
order $x,y,x,y$. Cutting at the two visits to $x$ and closing the two
resulting walks separately by disjoint arcs inside a small disk around
$x$ (each closing arc joins adjacent rays, as it connects different
strands) produces two closed walks crossing only at $y$, contradicting
Lemma~\ref{lem:parity}.
\end{proof}

\input{conditions}

%% file: pentagon.tex
\begin{figure}[htbp]
\centering
\begin{tikzpicture}[font=\small,>=Stealth]
  \foreach \i in {0,...,4} {
    \coordinate (v\i) at ({90-144*\i}:1.6);
  }
  \foreach \i/\j in {1/2,2/3,3/4,4/0} {
    \draw[ink,semithick] (v\i)--(v\j);
    \draw[ink,semithick,->] (v\i)--($(v\i)!.24!(v\j)$);
  }
  \draw[sea,very thick] (v0)--(v1);
  \draw[sea,very thick,->] (v0)--($(v0)!.23!(v1)$);
  \foreach \i in {0,...,4} {
    \fill (v\i) circle (1.45pt);
    \node at ({90-144*\i}:1.86) {$\i$};
  }
  \begin{scope}[shift={(3.05cm,0)}]
    \draw[sea,very thick,->] (0,0)--(5.6,0);
    \fill (0,0) circle (1.45pt) (5.6,0) circle (1.45pt);
    \node[left] at (0,0) {$0$};
    \node[right] at (5.6,0) {$1$};
    \node[above,text=sea] at (.7,0) {$e_0$};
    \draw[ink,semithick,->] (1.5,-.88)--(2.1,.88) node[above] {$e_2$};
    \draw[ink,semithick,->] (3.5,.88) node[above] {$e_3$}--(4.1,-.88);
    \node at (1.8,-1.23) {$+1$};
    \node at (3.8,-1.23) {$-1$};
  \end{scope}
\end{tikzpicture}
\caption{A thrackle of $C_5$ and the crossing pattern along $e_0$.
The right panel straightens $e_0$ and shows only the two strands
crossing it.}\label{fig:pentagon}
\end{figure}
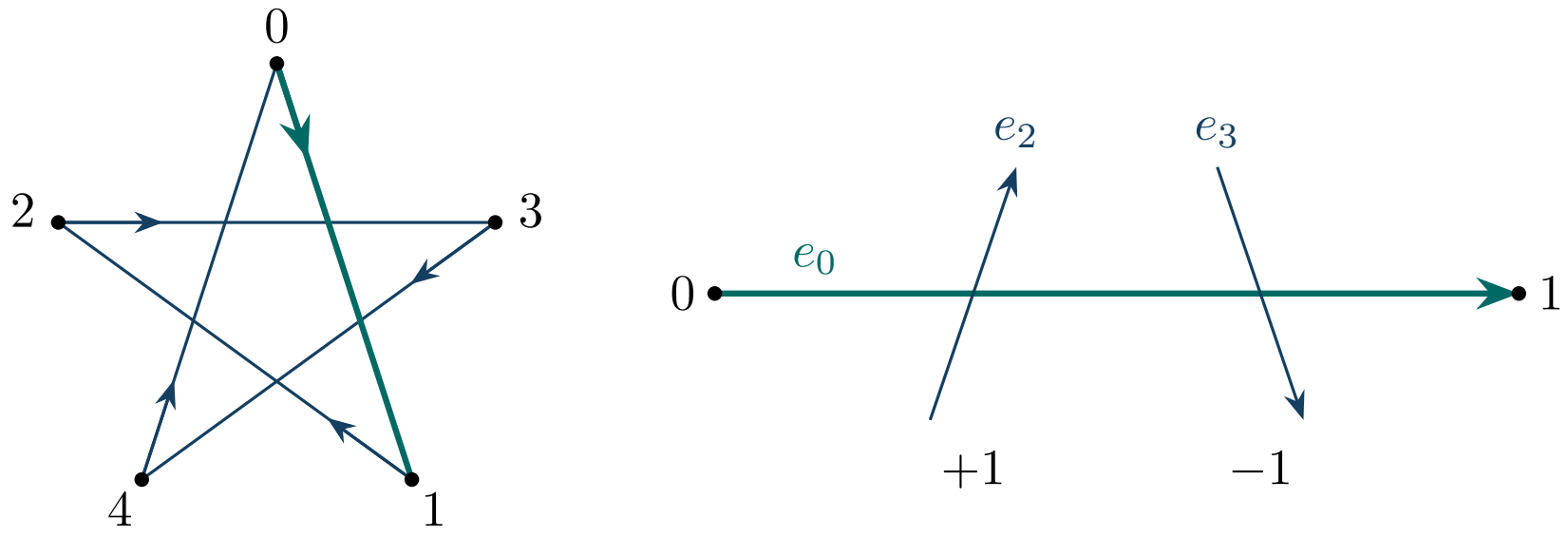

For example, direct the edges of the $5$-cycle in Figure~\ref{fig:pentagon}
from $i$ to $i+1$ modulo five and call them $e_i$. Along $e_0$ the two
crossings occur in the order $e_2<_{e_0} e_3$, with opposite signs.

%% file: hub.tex
\begin{figure}[htbp]
\centering
\begin{tikzpicture}[font=\small,>=Stealth,
  rim/.style={draw=black!48,thin,fill=ink!3},
  lobeA/.style={ink,line width=1.05pt},
  lobeB/.style={sea,line width=1.05pt},
  chordA/.style={ink,line width=.95pt,densely dashed},
  chordB/.style={sea,line width=.95pt,densely dashed}]
  \begin{scope}
    \draw[rim] (0,0) circle[radius=1.22];
    \draw[lobeA,->] (45:1.22)--(45:1.95) node[above right=-1pt] {$0$};
    \draw[lobeA,->] (135:1.95) node[above left=-1pt] {$s-1$} -- (135:1.22);
    \draw[lobeB,->] (225:1.22)--(225:1.95) node[below left=-1pt] {$s$};
    \draw[lobeB,->] (315:1.95) node[below right=-1pt] {$s+t-1$} -- (315:1.22);
    \draw[chordA] (45:1.22)--(135:1.22);
    \draw[chordB] (225:1.22)--(315:1.22);
    \foreach \a in {45,135} {\fill[ink] (\a:1.22) circle(1.3pt);}
    \foreach \a in {225,315} {\fill[sea] (\a:1.22) circle(1.3pt);}
    \node[font=\footnotesize,black!75] at (0,-2.08) {touching ($0$ crossings in disk)};
  \end{scope}
  \begin{scope}[shift={(6.4cm,0)}]
    \draw[rim] (0,0) circle[radius=1.22];
    \draw[lobeA,->] (45:1.22)--(45:1.95);
    \draw[lobeA,->] (225:1.95)--(225:1.22);
    \draw[lobeB,->] (135:1.22)--(135:1.95);
    \draw[lobeB,->] (315:1.95)--(315:1.22);
    \draw[chordA] (45:1.22)--(225:1.22);
    \draw[chordB] (135:1.22)--(315:1.22);
    \foreach \a in {45,225} {\fill[ink] (\a:1.22) circle(1.3pt);}
    \foreach \a in {135,315} {\fill[sea] (\a:1.22) circle(1.3pt);}
    \draw[fill=white,draw=black!70,semithick] (0,0) circle(2.1pt);
    \node[font=\footnotesize,black!75] at (0,-2.08) {alternating ($+1$ crossing in disk)};
  \end{scope}
\end{tikzpicture}
\caption{Reconnecting the two ends of each even lobe inside a small disk
at the common vertex $0$. A touching rotation (left, labelled in the
counterclockwise order $(0,s-1,s,s+t-1)$ of Section~\ref{sec:finite})
adds no crossing, whereas an alternating rotation (right) adds one and
makes the intersection count between the lobes odd.}
\label{fig:hub}
\end{figure}
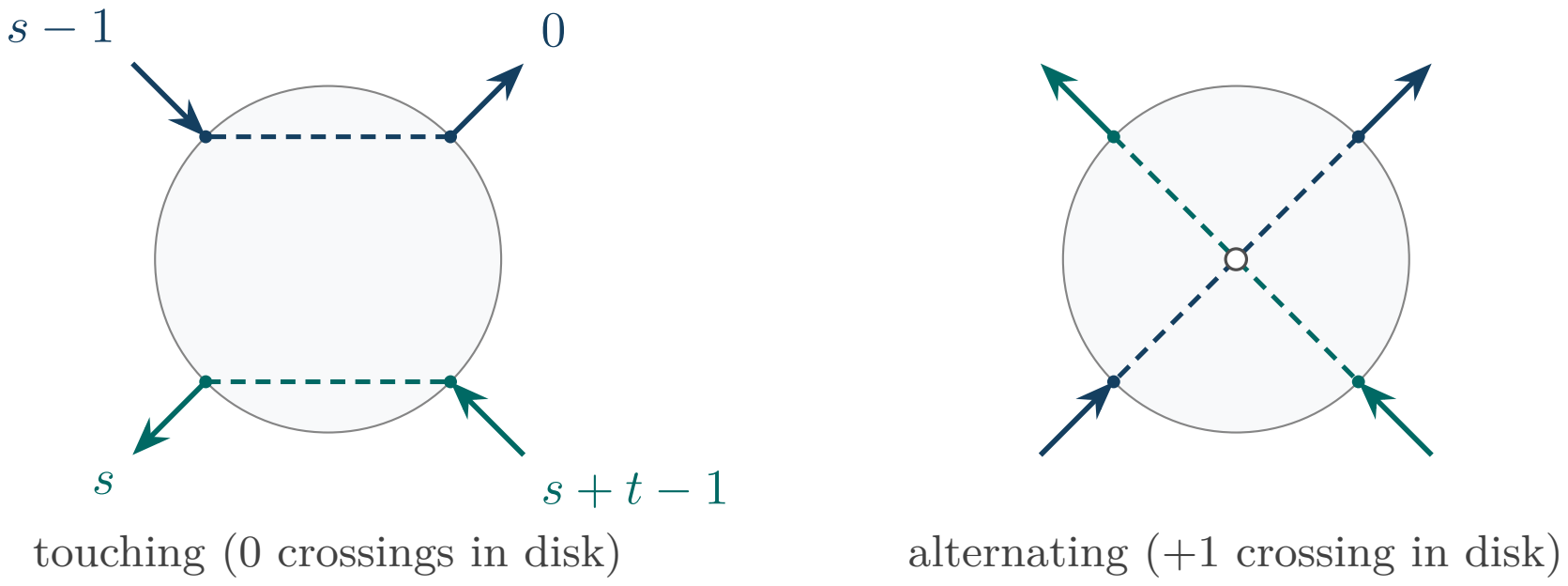

%% file: conditions.tex
\subsection{Triangles}

A \emph{triangle} $\tau=(u;a,b;r)$ consists of two distinct edges
$a,b$ incident to a vertex $u$ and an edge $r$ independent of both. Its
three sides are the intervals
\[
  u\ \text{to}\ a\cap r\ \text{on }a,\qquad
  u\ \text{to}\ b\cap r\ \text{on }b,\qquad
  a\cap r\ \text{to}\ b\cap r\ \text{on }r .
\]
Put $S=\{a,b,r\}$. For each edge $e\notin S$, let $J_\tau(e)$ be the set
of edges $s\in S\cap I(e)$ such that the crossing $e\cap s$ lies on the
indicated side of $\tau$ with respect to $<_s$.

\begin{condT}
For every triangle $\tau=(u;a,b;r)$ there exist a colour $c(z)\in\FF$
for each vertex $z\ne u$ and a colour $c(e,f)=c(f,e)\in\FF$ for each
pair of independent edges $e,f\notin S$ such that, writing $c_e$ for
these colours along $e\notin S$, any two coloured points $p<_e q$
satisfy
\[
 c_e(p)+c_e(q)=
 \bigl|\{s\in J_\tau(e):p<_e s<_e q\}\bigr|\pmod 2 .
\]
\end{condT}

In a thrackle the three sides of $\tau$ form a closed polygonal curve,
and every point to be coloured lies off it because edges avoid non-incident
vertices and crossings are double. Taking the winding number of this
curve modulo~$2$ yields the required colours, since its value changes
between two points on $e$ precisely at the crossings counted on the
right-hand side.

\subsection{Cuts}

Given a directed edge $r=xy$ from $x$ to $y$, for every vertex
$z\ne x,y$ and edge $e$ incident to $z$, the \emph{leg} of $e$ at $z$
runs from $z$ to the first point of $r$ encountered along $e$, namely
either the other endpoint of $e$ or the crossing $e\cap r$. Its free end
$E(e,z)$ lies in a cyclic list consisting of four blocks, where at each
corner we start with the counterclockwise predecessor of $r$ and omit
$r$ itself:
\begin{enumerate}
\item the left bank of $r$, ordered by $<_r$;
\item the corner at $y$, read clockwise;
\item the right bank of $r$, in the reverse of $<_r$;
\item the corner at $x$, read clockwise.
\end{enumerate}
When $\sgn(e,r)=+1$, the tail leg of $e$ ends on the left bank and the
head leg on the right bank, while for $\sgn(e,r)=-1$ the two banks are
interchanged (Figure~\ref{fig:cut}). The linear order $<_e$ determines
which crossings along $e$ lie on each leg.

\input{cut}

\begin{condK}
For every cut edge $r=xy$ the following two conditions hold.

\textup{(K1)} For each vertex $z\ne x,y$, the ends $E(e,z)$ of edges
incident to $z$ occur in the cyclic order $\rot(z)$.

\textup{(K2)} For any distinct vertices $z,w\notin\{x,y\}$, distinct
edges $e_1,e_2$ at $z$, and distinct edges $g_1,g_2$ at $w$, write
$P_i=E(e_i,z)$ and $Q_i=E(g_i,w)$. Orient the two-leg path from $P_1$
through $z$ to $P_2$ and the two-leg path from $Q_1$ through $w$ to
$Q_2$, setting $\epsilon=+1$ on a leg traversed along its edge
orientation and $\epsilon=-1$ otherwise. Then
\begin{equation}\label{eq:k2}
 \sum_{i,j}^{*}\epsilon(e_i,z)\epsilon(g_j,w)\sgn(e_i,g_j)
   =[Q_1\in(P_1,P_2)]-[Q_2\in(P_1,P_2)] ,
\end{equation}
where the starred sum ranges over all pairs $(i,j)\in\{1,2\}^2$ such
that $e_i,g_j$ are independent and $e_i\cap g_j$ lies on both chosen
legs, brackets denote $\{0,1\}$-valued indicators, and $(P_1,P_2)$ is
the open interval in the cyclic list.
\end{condK}

\begin{lemma}\label{lem:pattern}
The crossing pattern of every thrackle in general position satisfies
\textup{(T)} and \textup{(K)}.
\end{lemma}
\begin{proof}
We have already verified~\textup{(T)}. For~\textup{(K)}, take small
polygonal disks around $x$ and $y$ and join them by a narrow polygonal
strip following $r$, chosen thin enough (using disjoint neighbourhoods
around the finitely many bends and crossings and positive clearances
elsewhere) that each crossing of $r$ yields a single transverse passage
across the strip and no other contacts occur. The resulting region $N$
has connected interior and a single boundary circuit; traversing
$\partial N$ with $N$ on the right produces the four blocks listed
above.

Let $A$ be the simple closed curve obtained by concatenating the two-leg
path from $P_1$ through $z$ to $P_2$ (truncated at $\partial N$) with
the boundary arc of $\partial N$ from $P_2$ to $P_1$ in list order
(Figure~\ref{fig:cut}, right). Its winding number is constant inside
$N$, say equal to $h$, and by the right-to-left rule takes the value $h$
just outside $(P_1,P_2)$ and $h+1$ just outside $(P_2,P_1)$ away from
the endpoints. Because the two-leg path is simple, thin offsets along
its right and left sides remain connected even through the bend at $z$,
carrying the values $h$ and $h+1$ respectively as determined at $P_1$.
Any further leg at $z$ is disjoint from $A$ after leaving $z$; if it
lies in the counterclockwise sector from $e_1$ to $e_2$, it departs on the
right side of $A$ (potential $h$) and must therefore terminate in
$(P_1,P_2)$, proving~\textup{(K1)}.

Finally, evaluating the change in winding number along the two-leg path
from $Q_1$ through $w$ to $Q_2$ (stopping just short of $\partial N$ at
both ends) yields~\eqref{eq:k2}: the endpoint values are
$h+1-[Q_i\in(P_1,P_2)]$ for $i=1,2$, while each transverse crossing
contributes the signed term for its two legs. If both paths use the edge
$zw$, its two legs are separated by the cut along $r$ and contribute
nothing to each other.
\end{proof}

\subsection{Symmetries}

\begin{lemma}\label{lem:symmetry}
Satisfaction of \textup{(T)} and \textup{(K)} is preserved under
relabelling, under reversing an edge together with its crossing order
and all its signs, and under simultaneously reversing all rotations and
all crossing signs.
\end{lemma}
\begin{proof}
Vertex and edge labels play no role, and the triangle equations
in~\textup{(T)} depend only on betweenness along edges, which all three
operations preserve.

Reversing the cut edge $r$ cyclically shifts the four boundary blocks to
the order $3,4,1,2$ without altering their internal orderings. Reversing
any other edge preserves its two legs and their ends on $\partial N$; in
particular, if the edge crosses $r$, both its sign against $r$ and the
roles of its tail and head reverse, while in every term of~\eqref{eq:k2}
involving that edge both its traversal sign $\epsilon$ and its crossing
sign change sign.

Simultaneously reversing all rotations and all crossing signs exchanges
the two banks of $r$ and reverses both corner orderings, thereby
reversing the entire cyclic list and preserving~\textup{(K1)}. Both
sides of~\eqref{eq:k2} negate, since each $Q_i$ belongs to exactly one
of the two open intervals between $P_1$ and $P_2$.
\end{proof}

%% file: cut.tex
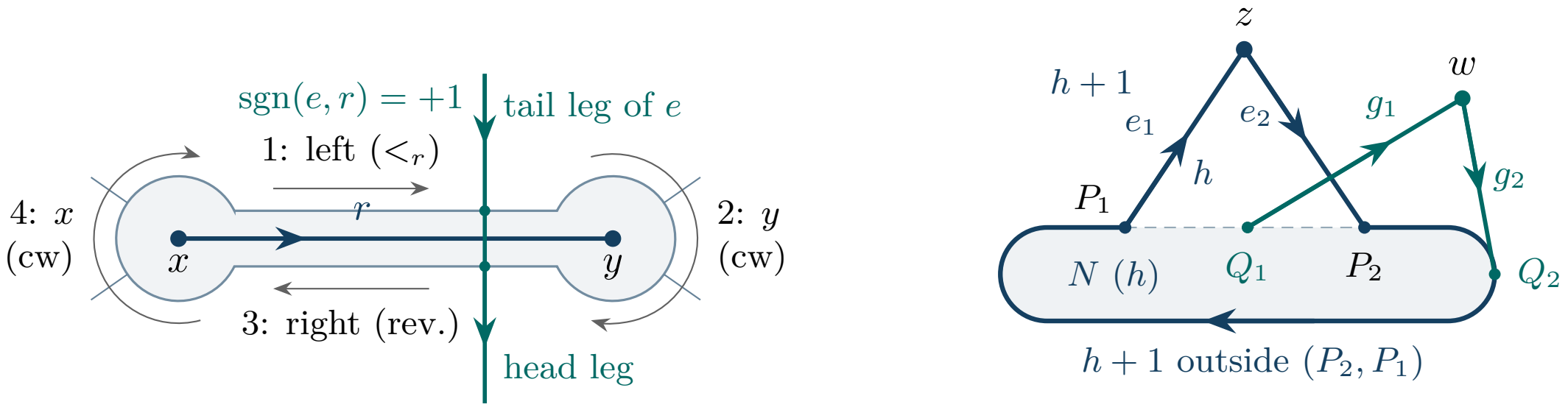
\begin{figure}[htbp]
\centering
\begin{tikzpicture}[font=\small,>=Stealth,
  vdot/.style={circle,fill=ink,inner sep=1.5pt},
  sdot/.style={circle,fill=sea,inner sep=1.45pt},
  blk/.style={->,black!62,thin}]
  \begin{scope}
    \draw[fill=ink!6,draw=ink!60,semithick]
      (1.001,0.25) -- (3.899,0.25)
      arc[start angle=153.49,end angle=-153.49,radius=0.56]
      -- (1.001,-0.25)
      arc[start angle=-26.51,end angle=-333.49,radius=0.56] -- cycle;
    \draw[ink,line width=1.1pt] (0.5,0)--(4.4,0);
    \draw[ink,line width=1.1pt,->] (0.5,0)--(1.65,0);
    \node[vdot,label={[yshift=2pt]below:$x$}] at (0.5,0) {};
    \node[vdot,label={[yshift=2pt]below:$y$}] at (4.4,0) {};
    \node[ink,above=1pt] at (2.15,0.0) {$r$};
    \draw[ink!65,thin] (0.5,0) ++(145:0.56) -- ++(145:0.40);
    \draw[ink!65,thin] (0.5,0) ++(215:0.56) -- ++(215:0.40);
    \draw[ink!65,thin] (4.4,0) ++(35:0.56) -- ++(35:0.40);
    \draw[ink!65,thin] (4.4,0) ++(-35:0.56) -- ++(-35:0.40);
    \draw[sea,line width=1.05pt] (3.25,1.48)--(3.25,-1.48);
    \draw[sea,line width=1.05pt,->] (3.25,1.48)--(3.25,0.84);
    \draw[sea,line width=1.05pt,->] (3.25,-0.25)--(3.25,-0.98);
    \fill[sea] (3.25,0.25) circle(1.4pt) (3.25,-0.25) circle(1.4pt);
    \node[sea,right] at (3.28,1.18) {\footnotesize tail leg of $e$};
    \node[sea,right] at (3.28,-1.18) {\footnotesize head leg};
    \node[sea,left] at (3.20,1.25) {\footnotesize $\sgn(e,r)=+1$};
    \draw[blk] (1.35,0.45)--(2.75,0.45);
    \node[font=\footnotesize,above=1pt] at (2.05,0.45) {1: left ($<_r$)};
    \draw[blk] (4.4,0) ++(105:0.76) arc[start angle=105,end angle=-105,radius=0.76];
    \node[font=\footnotesize,right,align=left] at (5.20,0) {2: $y$\\(cw)};
    \draw[blk] (2.75,-0.45)--(1.35,-0.45);
    \node[font=\footnotesize,below=1pt] at (2.05,-0.45) {3: right (rev.)};
    \draw[blk] (0.5,0) ++(-75:0.76) arc[start angle=-75,end angle=-285,radius=0.76];
    \node[font=\footnotesize,left,align=right] at (-0.30,0) {4: $x$\\(cw)};
  \end{scope}

  \begin{scope}[shift={(7.55cm,-0.32cm)}]
    \fill[ink!7] (0.75,-0.42) -- (4.35,-0.42)
      arc[start angle=-90,end angle=90,radius=0.42]
      -- (0.75,0.42) arc[start angle=90,end angle=270,radius=0.42] -- cycle;
    \draw[ink!45,thin,densely dashed] (1.45,0.42)--(3.60,0.42);
    \draw[ink,line width=1.2pt]
      (3.60,0.42) -- (4.35,0.42)
      arc[start angle=90,end angle=-90,radius=0.42]
      -- (0.75,-0.42) arc[start angle=270,end angle=90,radius=0.42]
      -- (1.45,0.42);
    \draw[ink,line width=1.2pt,->] (3.15,-0.42)--(2.15,-0.42);
    \draw[ink,line width=1.2pt] (1.45,0.42)--(2.52,2.02)--(3.60,0.42);
    \draw[ink,line width=1.2pt,->] (1.45,0.42)--(2.02,1.27);
    \draw[ink,line width=1.2pt,->] (2.52,2.02)--(3.08,1.19);
    \node[vdot,label=above:$z$] at (2.52,2.02) {};
    \fill[ink] (1.45,0.42) circle(1.6pt) (3.60,0.42) circle(1.6pt);
    \node[font=\footnotesize,above left=-1pt] at (1.45,0.44) {$P_1$};
    \node[font=\footnotesize,below=2pt] at (3.60,0.40) {$P_2$};
    \node[ink,left=2pt] at (1.95,1.34) {\footnotesize $e_1$};
    \node[ink,left=2pt] at (2.98,1.42) {\footnotesize $e_2$};
    \node[font=\footnotesize,ink] at (1.35,-0.02) {$N\ (h)$};
    \node[font=\footnotesize,ink] at (2.15,0.92) {$h$};
    \node[font=\footnotesize,ink] at (1.15,1.72) {$h+1$};
    \node[font=\footnotesize,ink] at (2.60,-0.80) {$h+1$ outside $(P_2,P_1)$};
    \draw[sea,line width=1.1pt] (2.55,0.42)--(4.48,1.58)--(4.77,0.0);
    \draw[sea,line width=1.1pt,->] (2.55,0.42)--(3.85,1.20);
    \draw[sea,line width=1.1pt,->] (4.48,1.58)--(4.64,0.72);
    \node[sdot,label=above:$w$] at (4.48,1.58) {};
    \fill[sea] (2.55,0.42) circle(1.5pt) (4.77,0.0) circle(1.5pt);
    \node[sea,font=\footnotesize,below=2pt] at (2.55,0.40) {$Q_1$};
    \node[sea,font=\footnotesize,right=2pt] at (4.77,0.0) {$Q_2$};
    \node[sea,font=\footnotesize,above] at (3.76,1.26) {$g_1$};
    \node[sea,font=\footnotesize,right] at (4.62,0.85) {$g_2$};
  \end{scope}
\end{tikzpicture}
\caption{Left: the neighbourhood $N$ of a cut edge $r=xy$, its four
boundary blocks traversed with $N$ on the right, and a crossing strand
with $\sgn(e,r)=+1$. Right: the closed circuit $A$ formed by the two
legs from $P_1$ through $z$ to $P_2$ and the boundary arc $(P_2,P_1)$
(solid). Its potential is $h$ inside $N$ and along $(P_1,P_2)$, and
$h+1$ along $(P_2,P_1)$; the path $Q_1\to w\to Q_2$ registers the jump
of $+1$ in \eqref{eq:k2}.}
\label{fig:cut}
\end{figure}

%% file: finite.tex
\section{The finite verification}\label{sec:finite}

\input{small}

\subsection{The eight figure-eights}

For part~\textup{(b)} of Theorem~\ref{thm:finite}, let $s\le t$ be even
integers with $s\ge6$ and $s+t\le22$. Since $\figeight{s}{t}$ has
$s+t-1$ vertices, Proposition~\ref{prop:h16} already excludes all pairs
with $s+t\le16$, leaving the sums $18$, $20$ and $22$, which give the
eight pairs in Table~\ref{tab:eight}. By Lemma~\ref{lem:touch} only the
touching rotation can occur. The pairs $(6,12)$, $(8,10)$ and $(10,10)$
also appear in Daley's list \cite{Daley}, where four-edge planarity is
tested against lookup tables of combinatorial maps; here we check all
eight pairs independently by combining signed cut tests with mod-$2$
intersection parities on four-edge subsets.

\begin{proposition}[computer-assisted]\label{prop:eight}
For each of the eight pairs $(s,t)$ in Table~\ref{tab:eight}, the graph
$\figeight{s}{t}$ admits no thrackle drawing with the touching rotation.
\end{proposition}

\begin{table}[htbp]
\centering
\small
\begin{tabular}{@{}ccrrrr@{}}
\toprule
$n$ & $(s,t)$ & Variables & Clauses & Additions & LRAT bytes \\
\midrule
17 & $(6,12)$  & $522\,553$    & $1\,826\,959$ & $8\,289\,919$  & $566\,777\,274$ \\
17 & $(8,10)$  & $522\,553$    & $1\,826\,959$ & $7\,462\,945$  & $616\,522\,363$ \\
\addlinespace
19 & $(6,14)$  & $791\,282$    & $2\,779\,505$ & $26\,428\,645$ & $3\,133\,404\,937$ \\
19 & $(8,12)$  & $791\,282$    & $2\,779\,505$ & $24\,652\,970$ & $3\,803\,086\,816$ \\
19 & $(10,10)$ & $791\,282$    & $2\,779\,505$ & $24\,408\,976$ & $4\,032\,183\,841$ \\
\addlinespace
21 & $(6,16)$  & $1\,145\,960$ & $4\,043\,473$ & $76\,703\,068$ & $23\,063\,652\,706$ \\
21 & $(8,14)$  & $1\,145\,960$ & $4\,043\,473$ & $73\,621\,908$ & $26\,481\,947\,139$ \\
21 & $(10,12)$ & $1\,145\,960$ & $4\,043\,473$ & $78\,562\,861$ & $30\,339\,472\,460$ \\
\bottomrule
\end{tabular}
\caption{One refutation per touching figure-eight rotation. Variables
and clauses refer to the initial formula, additions count accepted
clause additions prior to the empty clause, and the final column gives
the uncompressed LRAT byte count reported by the checker.}
\label{tab:eight}
\end{table}

Set $p=s/2$ and $q=t/2$. We index the two directed cycles of
$\figeight{s}{t}$ by the vertex lists
\[
 (0,1,\ldots,s-1),\qquad (0,s,s+1,\ldots,s+t-2),
\]
each closed back to~$0$, numbering the edges consecutively from~$0$ so
that the counterclockwise rotation at~$0$ is $(0,s-1,s,s+t-1)$
(Figure~\ref{fig:hub}). In any touching drawing, choosing the first dart
of each lobe after the other lobe to leave~$0$ yields precisely this
labelling, while every other vertex has degree two and carries a unique
cyclic order.

In both Lean specifications, rotations are stored with the graph and
vertices and edges are indexed by natural numbers. Unused indices are
appended in increasing order to each crossing list, unused edges take
numerical order, unspecified distinct pairs receive sign $+1$ in
increasing order and $-1$ in decreasing order, and unused vertices have
empty rotations. Because these total extensions leave all tests on
actual edges untouched, Lemma~\ref{lem:pattern} yields a satisfying
pattern in the Lean specification from any thrackle drawing.

\subsection{The computation}\label{sec:computation}

For each row of Table~\ref{tab:eight}, the Boolean formula retains
\textup{(K1)} and \textup{(K2)} while replacing the global triangle
colour variables of~\textup{(T)} by local intersection parities on
four edges at a time. Note that a single instance of~\textup{(K2)} can
still involve up to five edges, including the cut edge.

\emph{The ribbon intersection form.}
The \emph{planarization} of an abstract pattern turns each crossing into
a $4$-valent vertex, subdividing every edge in its prescribed crossing
order. At a positive crossing of $e$ with $f$, the counterclockwise
order of the four outgoing and incoming darts is $(e^+,f^+,e^-,f^-)$,
where $+$ points along the edge orientation
(Figure~\ref{fig:four-edges}, top left); at a negative crossing the two
darts of $f$ are interchanged, while original vertices retain their
rotations. Together these cyclic orders define an orientable ribbon
surface on which the planarization is cellularly embedded. A cycle over
$\FF$ selects segments of the planarization so that an even number of
darts is chosen at every vertex.

Given two $\FF$-cycles $X$ and $Y$, thicken each vertex into a small
disk and each segment into a strip. Inside each disk, pair the selected
darts of $X$ consecutively in the cyclic order and connect each pair by
a chord. Shift every segment of $Y$ slightly to the left of its edge
orientation within its strip and pair its shifted ends inside the disks
(Figure~\ref{fig:four-edges}, top right). Because a left shift moves an
outgoing dart counterclockwise and an incoming dart clockwise, a chord
of $X$ joining dart indices $i<j$ contributes
\[
 \#\{k\in Y: k\text{ outgoing},\ i\le k<j\}
 +\#\{k\in Y: k\text{ incoming},\ i<k\le j\} \pmod 2 ,
\]
counting the chords of $Y$ having exactly one shifted endpoint in the
intervening arc. Summing over all chords and disks gives the mod-$2$
homological intersection form $\omega(X,Y)$ on the ribbon surface, with
the half-open intervals correctly handling shared segments.

For the planarization of an actual plane thrackle, these disks and
strips embed directly in the plane, producing unions of closed polygonal
walks in transverse position; Lemma~\ref{lem:parity} therefore forces
\[
            \omega(X,Y)=0\qquad\text{for all }\FF\text{-cycles }X,Y ,
\]
which equivalently says that the ribbon surface has genus zero. For
arbitrary $p,q\ge3$, Lean also verifies the purely combinatorial
implication from an abstract pattern satisfying~\textup{(T)}
and~\textup{(K)} to $\omega\equiv 0$ (Table~\ref{tab:lean-map}). The
proof spans the cycle space by the two lobes together with one generator
per crossing (obtained by following the directed lobes from~$0$ to the
crossing along each of its two strands and summing modulo~$2$):
splitting each crossing into two strand points leaves a cycle with equal
boundary bits at the two points, which adding that crossing's generator
clears until only a sum of lobes remains. The formal proof checks
vanishing on generator pairs from~\textup{(T)} and~\textup{(K)} and
extends by bilinearity.

\emph{Four edges at a time.}
For four pairwise independent edges $a,b,c,d$, let $T_{abc}$ denote the
triangle cycle formed by the interval on each of $a,b,c$ between its
crossings with the other two. One necessary parity equation is
\[
                       \omega(T_{abc},T_{abd})=0.
\]
At the crossing $c\cap d$, the two cycles pass straight through on
opposite strands precisely when both intervals contain that crossing,
contributing
\[
  \bigl([a<_c d]+[b<_c d]\bigr)
  \bigl([a<_d c]+[b<_d c]\bigr) \pmod 2 ,
\]
while at the remaining five crossings the same chord rule handles turns
and shared segments, and crossings with edges outside $\{a,b,c,d\}$
contribute zero because the two cycles can use only the same straight
strand there. For $a<b<c<d$ we include this test together with the two
analogous tests using $\{a,c\}$ and $\{a,d\}$ as the common pair.

When some of the four edges share a vertex, we formally replace each
vertex by pairwise crossings of its incident edges: at the tail of an
edge we prepend its neighbours in rotation order (omitting the edge
itself), at the head we append them in reverse rotation order, and for
two edges directed out of the vertex we assign sign $+1$ to the earlier
edge against the later one (reversing the sign when one direction is
reversed). This yields an abstract pattern on disjoint pairwise-crossing
edges, and Lean verifies that $\omega\equiv 0$ on the original graph
implies the three four-edge parity tests on any four edges of the
blown-up pattern.

The encoder emits tests for the four types of four-edge subgraphs having
at least four independent pairs (Figure~\ref{fig:four-edges}, bottom):
up to isolated vertices, four single edges, a two-edge path and two
single edges, two disjoint two-edge paths, and a three-edge path
together with one single edge. Indeed, at most two of the six pairs can
share a vertex, and if two adjacent pairs share an edge their other
edges must meet opposite ends of it. For the last type only two of the
three equations are emitted; omitting any further necessary equation can
only enlarge the set of satisfying assignments.

\input{four_edges}

\emph{From intersections to clauses.}
The compact Boolean formula uses one variable per unordered independent
pair for its crossing sign and one comparison variable per unordered
pair of crossings along each edge, complementing the variable when the
arguments are swapped. For $x=[f<_e g]$, $y=[g<_e h]$ and $z=[f<_e h]$
with $f<g<h$, the clauses
\[
    (\neg x\lor\neg y\lor z),\qquad (x\lor y\lor\neg z)
\]
forbid both directed comparison cycles. Tseitin gates compute the
four-edge parities and the boundary comparisons for~\textup{(K1)}
and~\textup{(K2)}. For~\textup{(K2)}, each of the at most four summands
lies in $\{-1,0,1\}$; starting from sum zero, the encoder maintains a
Boolean indicator for each attainable partial sum, updates it one
summand at a time, and matches the final sum to the integer difference
on the right-hand side of~\eqref{eq:k2}.

As formalized in Lean~4 (Table~\ref{tab:lean-map}), any pattern
satisfying~\textup{(K1)}, \textup{(K2)} and $\omega\equiv 0$ extends
gate-by-gate to a satisfying assignment of the resulting formula, and
the formula contains no zero literal (allowing exact conversion from
signed $1$-based DIMACS literals to the standard library's $0$-based
indexing). Crucially, the soundness proof never needs to reconstruct a
drawing from a Boolean assignment.

\begin{proof}[Proof of Proposition~\ref{prop:eight}]
Suppose that one of the eight graphs in Table~\ref{tab:eight} admitted a
touching thrackle drawing. By Lemma~\ref{lem:pattern} and the
construction above, the corresponding formula $F$ generated from
$(p,q)=(s/2,t/2)$ would be satisfiable. We verified an LRAT refutation
of each formula using the compiled Lean checker
\texttt{compactstreamcheck}, which constructs $F$ internally from the
pair $(p,q)$ and reads only the proof stream as auxiliary input.

At every step the checker maintains a clause database $D$ satisfying the
formally proved invariant
\[
                   D\text{ unsatisfiable}\ \Longrightarrow\
                   F\text{ unsatisfiable}.
\]
This holds initially upon converting $F$ to the library format, and
clause deletions only weaken $D$. Each addition is checked by the Lean
standard library's verified reverse unit propagation (RUP) or resolution
asymmetric tautology (RAT) test, ensuring that satisfiability before the
addition implies satisfiability after it. The checker outputs
\texttt{unsat} only after a verified RUP derivation of the empty clause.
All eight runs returned \texttt{unsat} after a combined total of
$320\,131\,292$ nonterminal additions, giving the desired contradiction
in every case.
\end{proof}

\begin{proof}[Proof of Theorem~\ref{thm:finite}]
Part~\textup{(a)} is Proposition~\ref{prop:h16}. For part~\textup{(b)},
suppose that $G$ contains a subgraph isomorphic to $\figeight{p}{q}$
with $p,q\ge6$ even and $p+q\le22$, and restrict the drawing to this
subgraph. If $p+q\le16$, the subgraph has $p+q-1\le15$ vertices and two
cycles, contradicting part~\textup{(a)}. Otherwise $p+q\in\{18,20,22\}$,
so up to interchanging the lobes $(p,q)$ is one of the eight pairs in
Table~\ref{tab:eight}. By Lemma~\ref{lem:touch} its rotation at the
common vertex must be touching, contradicting Proposition~\ref{prop:eight}.
\end{proof}

For every row of Table~\ref{tab:eight}, the companion archive records
the parameters, checker build, exit status and verification transcript.
The SHA-256 digests of the archived and regenerated DIMACS formulae
agree from the header onward, and those of the uncompressed proof
streams match the recorded runs.

\subsection{Formalization map and trust boundary}\label{sec:trust}

Theorem~\ref{thm:finite} rests on the geometric arguments of
Section~\ref{sec:patterns}, the enumeration of graphs and rotations, and
the two SAT computations. Auditing the bridge between paper and code
requires checking that the Lean specifications (located in
\texttt{Spec.lean} under \texttt{ThrackleFormula} and
\texttt{ThrackleLocality}, together with~\textup{(T)} in
\texttt{CompactStream.lean}) agree with our definitions of crossing
signs, cut-boundary block orders and leg orientations
(\texttt{epsIn}, \texttt{epsOut}, and \texttt{sideCounts}).
Table~\ref{tab:lean-map} summarizes the correspondence between the main
mathematical statements and their Lean~4 declarations.

\begin{table}[htbp]
\centering
\footnotesize
\begin{tabular}{@{}lll@{}}
\toprule
Mathematical step & File & Key declarations \\
\midrule
\multicolumn{3}{@{}l}{\emph{Project \texttt{ThrackleFormula} ($n\le16$)}} \\
Graph constructors & \texttt{Graphs.lean} & graph and rotation builders \\
Encoder \& LRAT soundness & \texttt{Theorem.lean} & \texttt{formula\_sat}, \texttt{no\_pattern\_of\_lrat} \\
Streaming checker & \texttt{Stream.lean} & \texttt{no\_pattern\_of\_steps} \\
\addlinespace
\multicolumn{3}{@{}l}{\emph{Project \texttt{ThrackleLocality} (eight figure-eights)}} \\
Touching $\figeight{s}{t}$ \& $\omega(X,Y)$ & \texttt{Spec.lean} & \texttt{figureEightTouch}, \texttt{omegaRib}, \\
 & & \texttt{FullRibbonVanishing} \\
Vertex blow-up \& 4-edge laws & \texttt{GlobalBlowUp.lean}, & specialized 4-edge parity tests \\
 & \texttt{LocalityBlowUp.lean}, & \\
 & \texttt{CompactLawSound.lean} & \\
Compact SAT soundness & \texttt{CompactSAT.lean} & \texttt{compactFormulaOf}, \\
 & & \texttt{compactFormula\_sat\_and\_noZero} \\
Streaming LRAT checker & \texttt{CompactStream.lean} & \texttt{no\_even\_figure\_eight\_of\_compact\_steps} \\
\addlinespace
\multicolumn{3}{@{}l}{\emph{Project \texttt{HalfA} (unconditional bridge and discharging)}} \\
Pattern to $\omega\equiv 0$ bridge & \texttt{UnconditionalBridge.lean} & \texttt{satisfies\_implies\_fullRibbonVanishing}, \\
 & & \texttt{no\_even\_figure\_eight\_of\_compact\_steps} \\
Discharging \& core bound & \texttt{Discharging.lean} & \texttt{bound\_6\_5\_core} \\
\bottomrule
\end{tabular}
\caption{Correspondence between the mathematical arguments and the
three Lean~4.33.1 projects.}
\label{tab:lean-map}
\end{table}

Lean's kernel checks every general implication in
Table~\ref{tab:lean-map} using only the three standard axioms
\texttt{propext}, \texttt{Classical.choice} and \texttt{Quot.sound}. The
$488$ refutation checks in Proposition~\ref{prop:h16} and the eight in
Proposition~\ref{prop:eight} run as compiled Lean binaries with proof
fields erased, so they additionally trust the Lean compiler, runtime,
hardware, and faithful reporting of the runs. Because each checker
constructs its own formula and its soundness theorem covers arbitrary
action sequences (stopping as soon as the empty clause is derived), a
bug in the SAT solver or an external formula generator cannot falsely
certify a satisfiable instance.

For Theorem~\ref{thm:main}, the Lean theorem \texttt{bound\_6\_5\_core}
in \texttt{HalfA/Discharging.lean} takes an abstract finite map
satisfying Lemma~\ref{lem:sector-count} and Proposition~\ref{prop:faces}
and derives Proposition~\ref{prop:count} together with the leaf and
component reductions of Lemma~\ref{lem:reduction}. By contrast, the
passage from plane drawings to abstract patterns
(Section~\ref{sec:patterns}), the piecewise-linear path doubling
(Section~\ref{sec:doubling}), and the derivation of the face
inequalities from the parity embedding (Sections~\ref{sec:faces}
and~\ref{sec:meet}) are proved purely on paper here; there is no single
end-to-end Lean theorem taking a plane drawing as input and returning
Theorem~\ref{thm:main}.

%% file: small.tex
\subsection{The cases through sixteen vertices}

\begin{proposition}[computer-assisted, cf.\ \cite{Fil}]\label{prop:h16}
Every connected subgraph on at most sixteen vertices of a plane
thrackle contains at most one cycle.
\end{proposition}
\begin{proof}
Suppose a connected subgraph on at most $16$ vertices contains at least
two cycles. A spanning tree omits at least two edges (since a tree plus
one edge has only its fundamental cycle). Retaining the spanning tree
together with two omitted edges and repeatedly deleting leaves leaves a
connected subgraph with $m=n+1$ and minimum degree at least~$2$, so the
sum of $\deg(v)-2$ over all vertices is~$2$. Tracing degree-$2$ paths
between the remaining branch vertices yields either a single vertex of
degree~$4$ with two returning paths, or two vertices of degree~$3$
joined either by three internally disjoint paths or by one path with a
returning path at each end. Excluding $4$-cycles by Lemma~\ref{lem:c4},
every such graph belongs to one of the following three families on at
most $17$ edges:

\begin{center}\small
\begin{tabular}{@{}llr@{}}
\toprule
Type & Parameters (at most $17$ edges) & Count\\ \midrule
$\figeight{p}{q}$ & $3\le p\le q$, $4\notin\{p,q\}$ & $31$\\
$\DB(p,q,\ell)$ & $3\le p\le q$, $4\notin\{p,q\}$, $\ell\ge1$ & $106$\\
$\Theta(a,b,c)$ & $1\le a\le b\le c$, $b\ge2$, $4\notin\{a+b,a+c,b+c\}$ & $107$\\
\bottomrule
\end{tabular}
\end{center}
The counts sum one for each admissible tuple whose entries total at most
$17$. In every case two rotations suffice up to symmetry: at a
figure-eight, reversing the orientation around either lobe leaves only
the touching and alternating types, while with two trivalent vertices we
may reflect the drawing to fix the rotation at the first and test both
choices at the second. By Lemma~\ref{lem:symmetry} we may also fix
arbitrary edge orientations after labelling.

This yields $2(31+106+107)=488$ graph-with-rotation instances, which we
encode into propositional formulae following \cite{Fil}. Order bits
record which of two crossings comes first along an edge, with clauses
forbidding both directed $3$-cycles on every triple of crossings; a sign
bit per independent pair supplies opposite signs in the two orders;
Boolean gates encode the boundary comparisons and signed sums
of~\textup{(K)}; and fresh colour variables per triangle
encode~\textup{(T)}. As formalized in Lean~4
(Table~\ref{tab:lean-map}), any pattern satisfying~\textup{(T)}
and~\textup{(K)} extends uniquely across the intermediate gates to a
satisfying assignment of the generated formula.

For the $296$ instances through $14$ vertices and the $88$ instances on
$15$ vertices, the compiled Lean checker accepted LRAT refutations
converted from archived certificates; for the $104$ instances on $16$
vertices it accepted the solver's proof steps in streaming mode, in each
case regenerating the formula internally from the graph parameters. By
the formal soundness theorems of Section~\ref{sec:trust}, none of the
$488$ formulae is satisfiable, whereas a thrackle drawing of any listed
graph would supply a satisfying assignment by Lemma~\ref{lem:pattern}.
\end{proof}

%% file: four_edges.tex
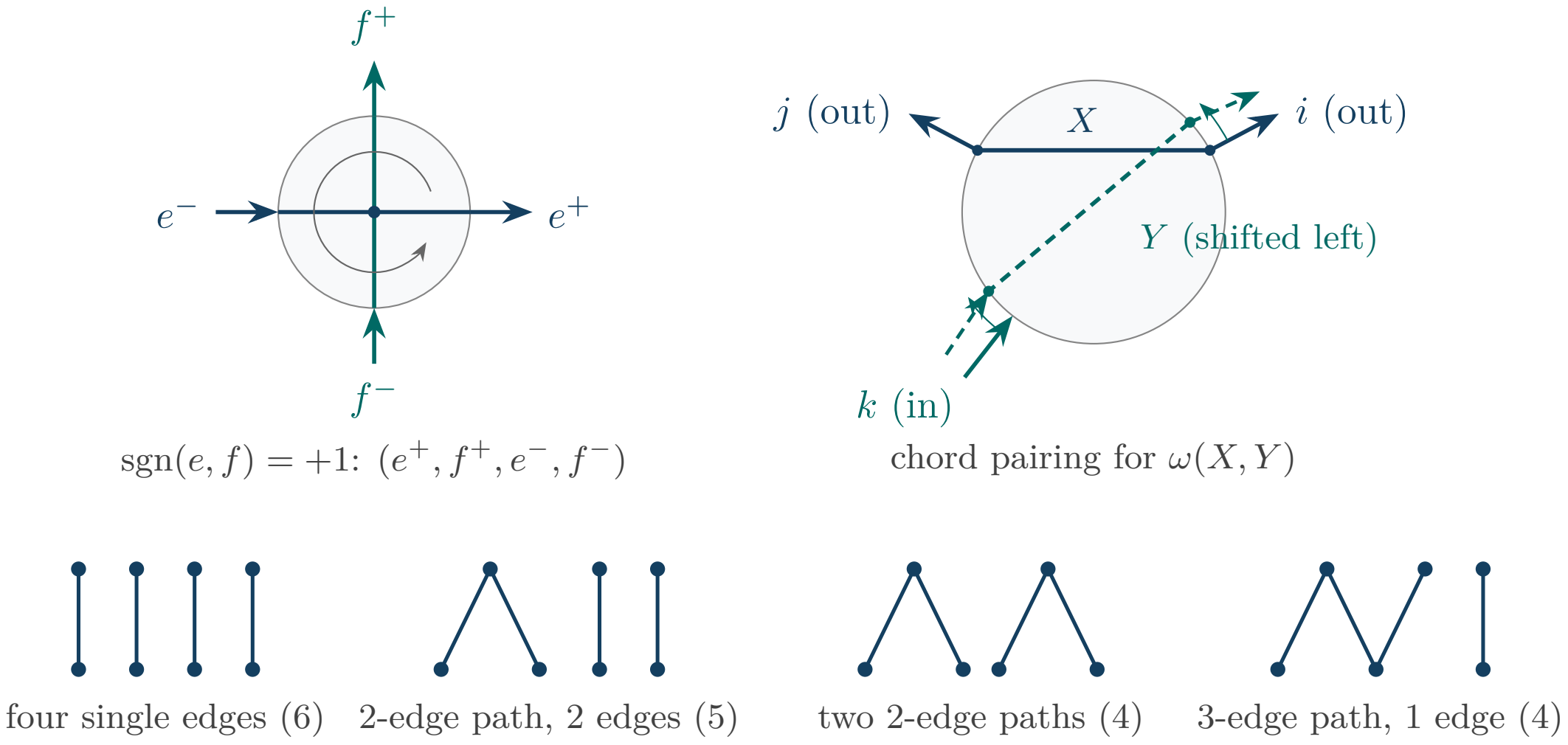
\begin{figure}[htbp]
\centering
\begin{tikzpicture}[font=\small,>=Stealth,
  vdot/.style={circle,fill=ink,inner sep=1.35pt},
  rim/.style={draw=black!48,thin,fill=ink!3}]
  \begin{scope}[shift={(1.1cm,0)}]
    \draw[rim] (0,0) circle[radius=0.86];
    \draw[ink,line width=1.05pt,->] (-1.42,0)--(-0.86,0);
    \draw[ink,line width=1.05pt] (-0.86,0)--(0.86,0);
    \draw[ink,line width=1.05pt,->] (0.86,0)--(1.42,0);
    \draw[sea,line width=1.05pt,->] (0,-1.36)--(0,-0.86);
    \draw[sea,line width=1.05pt] (0,-0.86)--(0,0.86);
    \draw[sea,line width=1.05pt,->] (0,0.86)--(0,1.36);
    \fill[ink] (0,0) circle(1.6pt);
    \node[ink,right] at (1.42,0) {$e^+$};
    \node[ink,left] at (-1.42,0) {$e^-$};
    \node[sea,above] at (0,1.36) {$f^+$};
    \node[sea,below] at (0,-1.36) {$f^-$};
    \draw[->,black!60,thin] (20:0.54) arc[start angle=20,end angle=330,radius=0.54];
    \node[font=\footnotesize,black!75] at (0,-2.22) {$\sgn(e,f)=+1$: $(e^+,f^+,e^-,f^-)$};
  \end{scope}

  \begin{scope}[shift={(7.55cm,0)}]
    \draw[rim] (0,0) circle[radius=1.18];
    \draw[ink,line width=1.05pt,->] (28:1.18)--(28:1.88) node[right] {$i$ (out)};
    \draw[ink,line width=1.05pt,->] (152:1.18)--(152:1.88) node[left] {$j$ (out)};
    \draw[sea,line width=1.05pt,->] (232:1.88) node[below left=-2pt] {$k$ (in)} -- (232:1.18);
    \draw[ink,line width=1.1pt] (28:1.18)--(152:1.18);
    \fill[ink] (28:1.18) circle(1.4pt) (152:1.18) circle(1.4pt);
    \node[ink,font=\footnotesize,above] at (-0.1,0.58) {$X$};
    \draw[sea,line width=1.05pt,densely dashed] (43:1.18)--(217:1.18);
    \draw[sea,line width=.9pt,densely dashed,->] (43:1.18)--(36:1.84);
    \draw[sea,line width=.9pt,densely dashed,->] (224:1.84)--(217:1.18);
    \fill[sea] (43:1.18) circle(1.4pt) (217:1.18) circle(1.4pt);
    \node[sea,font=\footnotesize,right] at (0.28,-0.25) {$Y$ (shifted left)};
    \draw[->,sea,thin] (28:1.36) arc[start angle=28,end angle=46,radius=1.36];
    \draw[->,sea,thin] (232:1.36) arc[start angle=232,end angle=214,radius=1.36];
    \node[font=\footnotesize,black!75] at (0,-2.22) {chord pairing for $\omega(X,Y)$};
  \end{scope}

  \begin{scope}[shift={(-1.55cm,-4.10cm)}]
    \begin{scope}[shift={(0,0)}]
      \foreach \x in {0,0.52,1.04,1.56} {
        \draw[ink,line width=.95pt] (\x,0)--(\x,0.90);
        \node[vdot] at (\x,0) {}; \node[vdot] at (\x,0.90) {};
      }
      \node[font=\footnotesize,black!75] at (0.78,-0.45) {four single edges (6)};
    \end{scope}
    \begin{scope}[shift={(3.25cm,0)}]
      \draw[ink,line width=.95pt] (0,0)--(0.44,0.90)--(0.88,0);
      \node[vdot] at (0,0) {}; \node[vdot] at (0.44,0.90) {}; \node[vdot] at (0.88,0) {};
      \foreach \x in {1.42,1.94} {
        \draw[ink,line width=.95pt] (\x,0)--(\x,0.90);
        \node[vdot] at (\x,0) {}; \node[vdot] at (\x,0.90) {};
      }
      \node[font=\footnotesize,black!75] at (0.97,-0.45) {2-edge path, 2 edges (5)};
    \end{scope}
    \begin{scope}[shift={(7.05cm,0)}]
      \foreach \dx in {0,1.20} {
        \draw[ink,line width=.95pt] (\dx,0)--(\dx+0.44,0.90)--(\dx+0.88,0);
        \node[vdot] at (\dx,0) {}; \node[vdot] at (\dx+0.44,0.90) {}; \node[vdot] at (\dx+0.88,0) {};
      }
      \node[font=\footnotesize,black!75] at (1.04,-0.45) {two 2-edge paths (4)};
    \end{scope}
    \begin{scope}[shift={(10.75cm,0)}]
      \draw[ink,line width=.95pt] (0,0)--(0.44,0.90)--(0.88,0)--(1.32,0.90);
      \node[vdot] at (0,0) {}; \node[vdot] at (0.44,0.90) {};
      \node[vdot] at (0.88,0) {}; \node[vdot] at (1.32,0.90) {};
      \draw[ink,line width=.95pt] (1.84,0)--(1.84,0.90);
      \node[vdot] at (1.84,0) {}; \node[vdot] at (1.84,0.90) {};
      \node[font=\footnotesize,black!75] at (0.92,-0.45) {3-edge path, 1 edge (4)};
    \end{scope}
  \end{scope}
\end{tikzpicture}
\caption{Top: dart order at a positive crossing in the planarization
(left) and the left shift of $Y$ inside a vertex disk (right), where an
outgoing shared dart $i$ moves counterclockwise into $(i,j)$ and an
incoming dart $k$ moves clockwise. Bottom: the four four-edge types used
by the encoder, with their numbers of independent pairs.}
\label{fig:four-edges}
\end{figure}

%% file: bound.tex
\section{From Theorem~\ref{thm:finite} to Theorem~\ref{thm:main}}\label{sec:bound}

In this section we deduce Theorem~\ref{thm:main} using
Theorem~\ref{thm:finite} as our sole computational input.
Part~\textup{(a)} ensures that every face of length at most $16$ in the
Cairns--Nikolayevsky parity embedding is bounded by a simple cycle, while
part~\textup{(b)} is invoked twice via Woodall's path doubling: first to
constrain how short faces can intersect, and second to lower-bound the
gaps separating distinct short faces along a longer facial walk.

\begin{lemma}\label{lem:reduction}
Let $\mathcal G$ be a family of finite graphs closed under taking
subgraphs, and let $b>0$. If $5m\le6n-b$ holds for every connected graph
in $\mathcal G$ of minimum degree at least~$2$ with $m>n$, then every
graph in $\mathcal G$ satisfies $5m\le6n$, and for $n\ge b$ it satisfies
$m\le\lfloor(6n-b)/5\rfloor$.
\end{lemma}
\begin{proof}
Deleting a leaf from a connected component with $m>n$ preserves both
connectedness and $m>n$, so repeated leaf deletion produces a nonempty
connected graph of minimum degree at least~$2$ satisfying $6n-5m\ge b$.
Restoring each deleted leaf increases $6n-5m$ by~$1$, while every
component with $m\le n$ contributes at least its number of vertices to
$6n-5m$. Summing over all components yields $6n-5m\ge\min(b,n)$, from
which both assertions follow by integrality.
\end{proof}

\input{doubling}
\input{faces}
\input{charge}

%% file: doubling.tex
\Needspace{8\baselineskip}
\subsection{Doubling a path}\label{sec:doubling}

When two cycles share a path, or a path joins two disjoint cycles,
Woodall's path-doubling operation \cite{Woodall,FP} draws a second copy
of the path that shares one endpoint and splits the other, producing a
figure-eight in the same plane. For completeness we give a
self-contained piecewise-linear verification of this construction, using
a single local model at every vertex after the first, including the
split endpoint.

Consider a polygonal thrackle of a simple graph containing a simple
directed path
\[
 P=(u=v_0,e_1,v_1,\ldots,e_k,v_k=v),\qquad k\ge 1,
\]
such that $u$ and $v$ have degree~$3$, every internal vertex $v_1,\ldots,v_{k-1}$
has degree~$2$, and no edge outside $P$ joins $u$ to $v$. Write
$(e_1,g,h)$ for the counterclockwise cyclic order at $u$. We construct a
parallel path
\[
 P'=(u,e'_1,v'_1,\ldots,e'_k,v'_k=v')
\]
with new vertices $v'_1,\ldots,v'_k$; of the two old edges incident to
$v$ other than $e_k$, one remains at $v$ and the other is reassigned to
$v'$, depending on the side from which $e'_k$ approaches $v$.

\paragraph{Along the edges.}
Choose pairwise disjoint small polygonal disks around all vertices,
bends and crossings of the drawing so that each disk meets only the
straight segments incident with its centre. Outside these disks the
remaining straight segments are disjoint and therefore admit pairwise
disjoint thin strips. We route $e'_j$ beside $e_j$ inside its strip, on
the right of $e_j$ for odd $j$ and on the left for even $j$ (looking
from $u$ towards $v$), connecting across each bend disk on the chosen side.
Inside every crossing disk we use parallel straight segments for each
passing edge and its copy (if present); choosing the offsets small
enough guarantees that every line in one direction crosses every line in
the other at a distinct interior point of the disk. Since there are only
finitely many disks, all offsets can be chosen simultaneously.

\paragraph{At the initial vertex.}
Inside the disk of $u$, draw $e'_1$ from $u$ just clockwise of $e_1$,
producing the counterclockwise order $(e_1,g,h,e'_1)$ with no crossing
in this disk.

\paragraph{At the remaining vertices.}
In the disk of $v_j$ ($1\le j\le k$), denote the incoming edges by
$e=e_j$ and $e'=e'_j$. Set $x=e_{j+1}$ and $y=e'_{j+1}$ if $j<k$, while
for $j=k$ let $x,y$ be the two old edges at $v$ other than $e_k$, named
so that the four boundary points appear in the cyclic order
\[
    (e,e',x,y),
\]
read counterclockwise for odd $j$ and clockwise for even $j$. This
naming is always possible at $v_k$ because $e'$ arrives immediately
beside $e$, and it holds automatically at every internal vertex: for odd
$j$, the right side of the incoming edge follows it counterclockwise on
the disk boundary, just as the left side of the outgoing edge follows
the outgoing edge, whereas for even $j$ both orders reverse.

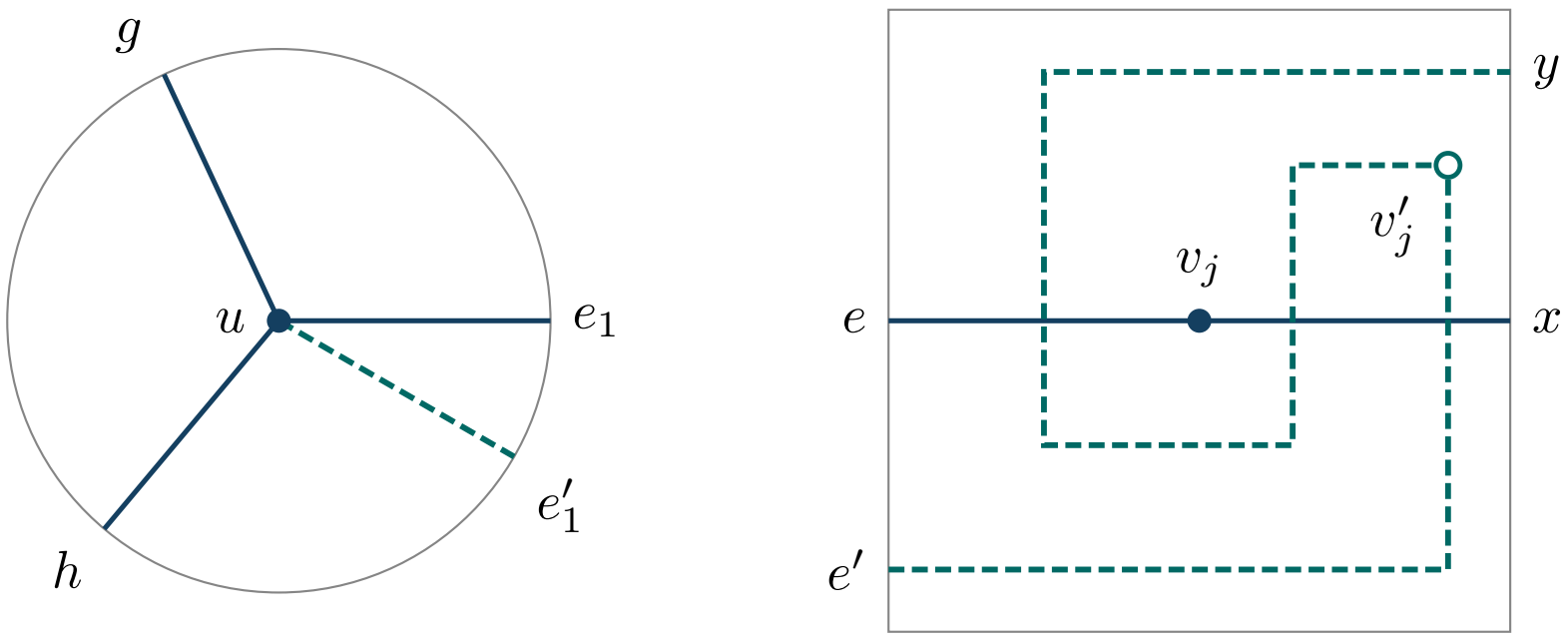
\begin{figure}[htbp]
\centering
\begin{tikzpicture}[font=\small,
  old/.style={line width=.95pt,draw=ink},
  copy/.style={line width=1.1pt,draw=sea,dash pattern=on 3pt off 1.4pt},
  rim/.style={draw=black!48,thin},
  vertex/.style={circle,fill=ink,inner sep=1.6pt},
  split/.style={circle,fill=white,draw=sea,line width=.9pt,inner sep=1.6pt}]
 \begin{scope}[x=1.8cm,y=1.8cm]
   \draw[rim] (0,0) circle[radius=1];
   \draw[old] (0,0)--(0:1) node[right] {$e_1$};
   \draw[old] (0,0)--(115:1) node[above left] {$g$};
   \draw[old] (0,0)--(230:1) node[below left] {$h$};
   \draw[copy] (0,0)--(330:1) node[below right,text=black] {$e'_1$};
   \node[vertex,label=left:$u$] at (0,0) {};
 \end{scope}
 \begin{scope}[shift={(6.1cm,0)},x=.206cm,y=.206cm]
   \draw[rim] (-10,-10) rectangle (10,10);
   \draw[old] (-10,0) node[left] {$e$} -- (10,0) node[right] {$x$};
   \draw[copy] (-10,-8) node[left,text=black] {$e'$} -- (8,-8) -- (8,5)
     -- (3,5) -- (3,-4) -- (-5,-4) -- (-5,8) -- (10,8)
     node[right,text=black] {$y$};
   \node[vertex,label=above:$v_j$] at (0,0) {};
   \node[split,label=below left:$v'_j$] at (8,5) {};
 \end{scope}
\end{tikzpicture}
\caption{The start at $u$ and the disk at $v_j$ for odd $j$.
The dashed arcs meet at the new vertex. At the final disk $y$ is
the old edge whose end moves to $v'$. For even $j$ reflect the
right panel in its horizontal axis.}\label{fig:double-disks}
\end{figure}

Inside the disk of $v_j$ we join $e$ to $x$ at $v_j$ and $e'$ to $y$ at
$v'_j$ according to the model in $[-10,10]^2$ shown in
Figure~\ref{fig:double-disks}, whose consecutive vertices are
\[
\begin{array}{c@{\quad}l}
 e  & (-10,0),\ (0,0),\\
 x  & (0,0),\ (10,0),\\
 e' & (-10,-8),\ (8,-8),\ (8,5),\\
 y  & (8,5),\ (3,5),\ (3,-4),\ (-5,-4),\ (-5,8),\ (10,8)
\end{array}
\]
for odd $j$, and its reflection across the horizontal axis for even $j$.
Because only the cyclic order of the four boundary points matters, we
transplant the model into the convex polygonal disk at $v_j$ via an
order-preserving piecewise-linear boundary homeomorphism matching those
four points, subdivided at all corners of both boundaries and extended
linearly on triangles from the centre, replacing the old interior
segments entirely.

\paragraph{Checking the intersections.}

In this model, $e$ and $x$ meet only at $v_j=(0,0)$, while the simple
arcs $e'$ and $y$ meet only at $v'_j=(8,5)$. Their vertical segments
cross the horizontal axis in exactly three points, giving the complete
crossing list for odd $j$ (preserved under reflection for even $j$):
\[
\begin{array}{c|ccc}
 \text{pair}& (e,y)&(x,y)&(x,e')\\ \hline
 \text{point}&(-5,0)&(3,0)&(8,0)
\end{array}
\]
In particular, $e$ and $e'$ are disjoint inside the disk. Should the
piecewise-linear coordinate map place a bend at one of these crossings,
we replace the two arcs by chords inside a still smaller convex disk;
their boundary endpoints alternate, so the crossing remains transverse.

To verify the global thrackle condition, associate each copied edge
$e'_j$ with its original $e_j$ and every other edge with itself. Every
edge is simple because its original was simple, the strips follow it
once, and each model piece is simple. For any two distinct edges there
are three cases:
\begin{itemize}
\item If their originals are independent, splitting vertices cannot make
them adjacent, and their only shared disk is the old crossing disk of
their originals, where they cross once.
\item If their originals are distinct and adjacent, the two edges can
meet only inside the disk of the old shared vertex. At $u$ and every
unchanged vertex all incident edges still meet solely at that vertex. In
the disk of each $v_j$ ($j\ge1$), the pairs $(e,x)$ and $(e',y)$ remain
adjacent, while $(e,y)$ and $(e',x)$ become independent and cross once;
at the final disk $v_k$ alone, $(x,y)$ also has distinct originals,
becomes independent, and crosses once.
\item Finally, a copied pair $(e_j,e'_j)$ is disjoint along its strip
and in the terminal disk of $e_j$; for $j=1$ it meets at $u$, whereas
for $j>1$ it forms the pair $(x,y)$ in the disk of $v_{j-1}$ and hence
crosses once there.
\end{itemize}
This verifies the thrackle condition even when $k=1$, in which case
$e_1$ and $e'_1$ meet at $u$ with no internal disks, and the hypothesis
that no edge outside $P$ joins $u$ to $v$ ensures that neither $x$ nor
$y$ at $v_k$ coincides with $g$ or $h$.

\Needspace{10\baselineskip}
\paragraph{The two reductions.}

\begin{lemma}\label{lem:theta}
Let $a\ge1$, $b,c\ge2$ and $a\equiv b\equiv c\pmod{2}$.
If $\Theta(a,b,c)$ is thrackleable, then $\figeight{a+b}{a+c}$
admits a thrackle drawing with touching rotation.
\end{lemma}
\begin{proof}
Direct all three paths from $u$ to $v$ and double the path of length
$a$; since $b,c\ge2$, no edge outside this path joins $u$ to $v$, so the
construction applies even for $a=1$. At the split endpoint $v$, one of
the two remaining paths stays at $v$ while the other moves to $v'$,
producing two even cycles of lengths $a+b$ and $a+c$ meeting only at
$u$. By Lemma~\ref{lem:touch} their rotation at $u$ must be touching
(in particular, the path starting with $g$ must stay at $v$, since
pairing $g$ with $e'_1$ would make the lobes alternate in
$(e_1,g,h,e'_1)$).
\end{proof}

\begin{lemma}\label{lem:dumbbell}
Let $p,q\ge3$ and $\ell\ge1$. If $\DB(p,q,\ell)$ is thrackleable,
then $\figeight{p+2\ell}{q}$ admits a thrackle drawing with touching
rotation.
\end{lemma}
\begin{proof}
Double the joining path of length $\ell$ from $u\in V(C_q)$ to
$v\in V(C_p)$; since the two cycles are disjoint, no other edge joins
$u$ to $v$. Splitting $v$ opens $C_p$ into a path of length $p$ from $v$
to $v'$, which combines with the original joining path and the reversed
copy into a simple cycle of length $p+2\ell$ meeting $C_q$ only at $u$.
In the counterclockwise order $(e_1,g,h,e'_1)$ at $u$, the two edges
$g,h$ of $C_q$ are consecutive and so are $e'_1,e_1$, so the rotation is
touching regardless of the parity of $\ell$.
\end{proof}

%% file: faces.tex
\subsection{The parity embedding and its faces}\label{sec:faces}

Fix a polygonal thrackle of a connected graph $G$ in general position
such that every vertex has degree at least~$2$ and $m>n$, and set
$\chi=2$ if $G$ is bipartite and $\chi=1$ otherwise. Following Cairns
and Nikolayevsky \cite{CN2000,CN2009}, we construct the all-twisted
ribbon surface of $G$ (whose capped surface is the sphere $S^2$ when
$\chi=2$ and the real projective plane $\mathbb{RP}^2$ when $\chi=1$),
so that facial boundary walks follow edges of $G$ straight through all
plane crossings.

Take a small disk around each vertex, marking one boundary interval per
incident edge in the cyclic order of the drawing, and call the boundary
gaps between consecutive intervals \emph{sectors}. Attach a separate
rectangular band for each edge with a half-twist: traversing an edge
from $u$ to $v$, the long side of its band starting on the left at $u$
terminates on the right at $v$, and conversely, where left and right are
measured along the direction of travel in the drawing. The bands are
abstractly disjoint even where the edges cross in the plane.

The boundary circles of this union of disks and bands alternate between
sectors and long sides of bands. We call these boundary circles
\emph{faces} (equivalently, cap each circle by a disk), writing $f$ for
their number and $d(F)$ for the number of band sides around $F$. Each
band side and each sector appears in exactly one face, and the other
long side of the same band is the \emph{opposite} side. Because every
vertex has degree at least~$2$, the projected closed walk $\partial F$
in $G$ never immediately reverses an edge, including across the wrap
from its last edge to its first (Figure~\ref{fig:ribbon}, left).

\input{ribbon}

\begin{lemma}[cf.\ \cite{CN2000,CN2009}]\label{lem:sector-count}
The faces of the parity embedding satisfy
\[
   \sum_F d(F)=2m,\qquad n-m+f=\chi,
\]
and every face has even length at least~$6$.
\end{lemma}

\begin{proof}
The first identity counts the two long sides of every band. For the
second, consider $\FF$-colourings of the faces, and associate to each
colouring the edge set $A$ consisting of those edges whose two band
sides receive different colours. Every vertex has even degree in $A$,
since the colour changes an even number of times around each vertex
disk. Moreover, every attainable set $A$ arises from exactly two
colourings: when $A=\emptyset$ all sectors at each vertex agree, and
agreement propagates along the bands by connectedness, so any two
colourings yielding the same $A$ differ by a constant shift.

To characterize the attainable sets, let $A\subseteq E(G)$ have even
degree at every vertex. Colour the sectors independently around each
vertex so that the colour changes across an edge interval if and only if
that edge belongs to $A$. For each edge $e$, let $t_e\in\FF$ be the sum
of the colours at the two ends of one long side of its band; this is
well defined because switching to the opposite side changes both
endpoints by $\mathbf 1_{e\in A}$. Flipping all sector colours at a
vertex toggles $t_e$ on every incident edge, so we can make $t_e=0$ for
all $e$ (producing a valid face colouring realizing $A$) if and only if
$\sum_{e\in C}t_e=0$ on every simple cycle $C$ (necessity is clear since
vertex flips preserve cycle sums, and sufficiency follows by zeroing
$t_e$ outwards along a spanning tree).

We claim that for every simple cycle $C$,
\begin{equation}\label{eq:sector-sum}
   \sum_{e\in C}t_e=|A|\,|C| \quad\text{in }\mathbb F_2 .
\end{equation}
Orient $C$ and route a polygonal copy slightly to its left in the plane
drawing, joining the two left offsets inside each vertex disk by an arc
just inside the rim running clockwise from the incoming edge to the
outgoing edge (Figure~\ref{fig:ribbon}, right). Let $N$ be the total
number of crossings of these inner arcs with rays of $A$, summed over
all vertices of $C$. At each vertex of $C$ the incoming and outgoing
left sector colours differ by the parity of that vertex's contribution
to $N$, while along each edge $e\in E(C)$ the two left colours differ by
$t_e+\mathbf 1_{e\in A}$ because of the half-twist. Summing around $C$
gives
\[
    \sum_{e\in C}t_e=N+|A\cap E(C)| \pmod 2 .
\]
Outside the vertex disks, using disjoint neighbourhoods of all crossings
and thin strips along the intervening arcs, the offset copy misses its
own edge and crosses $A$ exactly once for each ordered pair of
independent edges in $A\times E(C)$. Meanwhile, the number of ordered
pairs of distinct adjacent edges in $A\times E(C)$ is
\[
   \sum_{v\in V(C)}2\deg_A(v)-2|A\cap E(C)|,
\]
which is even. Since $A$ has even degrees everywhere, it decomposes into
closed walks, so the total crossing count between $A$ and the offset
copy is even by Lemma~\ref{lem:parity}. Subtracting the equal and
adjacent pairs from $|A|\,|C|$ therefore yields~\eqref{eq:sector-sum}.

The space of even-degree edge sets $A$ has size $2^{m-n+1}$ (specify $A$
freely outside a spanning tree and propagate inwards from the leaves;
even degree at the root is automatic). If $G$ is bipartite, every cycle
has even length, so all $2^{m-n+1}$ sets satisfy~\eqref{eq:sector-sum}
and are attainable. Otherwise $G$ contains an odd cycle, and toggling
this cycle flips the parity of $|A|$, leaving exactly half of the sets
attainable. Equating the number of attainable sets to $2^{f-1}$ gives
$n-m+f=\chi$.

Finally, along a directed facial walk each sector preserves the side of
travel whereas each half-twisted band reverses it, forcing $d(F)$ to be
even. Length~$2$ would require an immediate reversal in a simple graph,
and a non-backtracking walk of length~$4$ would form a $4$-cycle,
contradicting Lemma~\ref{lem:c4}.
\end{proof}

\Needspace{14\baselineskip}
\subsection{Where two faces can meet}\label{sec:meet}

Before analysing face intersections we record a direct consequence of
Theorem~\ref{thm:finite}(a).

\begin{lemma}\label{lem:excursion}
Every face of length at most $16$ in the parity embedding is bounded by
a simple cycle, and no two faces of length at most $16$ bound the same
cycle. Moreover, if $X$ is a cycle of length $p$ in $G$, then every
nonempty non-backtracking walk of length $b$ that starts and ends on $X$
(possibly at the same vertex), uses no edge of $X$, and has no internal
vertex on $X$ satisfies
\begin{equation}\label{eq:excursion}
                         b\ge 18-p .
\end{equation}
\end{lemma}
\begin{proof}
By Theorem~\ref{thm:finite}(a), any connected subgraph of minimum degree
at least~$2$ on at most $16$ vertices must be a cycle (any higher degree
would give $m>n$). Since a facial walk never immediately reverses, the
edges of a face of length at most $16$ form a simple cycle traversed
once; if two faces traced the same cycle, they would occupy both sectors
between the two cycle edges at every vertex of the cycle, forcing every
vertex on the cycle to have degree~$2$ in $G$ and hence $G$ itself to be
that cycle, contradicting $m>n$.

For the second claim, the union of $X$ with the walk is connected, has
minimum degree at least~$2$, and strictly contains $X$, so it has at
least $17$ vertices. Since a walk of length $b$ adds at most $b-1$ new
vertices, we obtain $p+(b-1)\ge 17$, which gives~\eqref{eq:excursion}.
\end{proof}

Call a face \emph{short} if $d(F)\le 10$, and set $w(s)=6-s/2$ for
$s\in\{6,8,10\}$. For faces $F$ and $X$, let $a(F,X)$ denote the number
of band sides of $F$ opposite to $X$, counted with multiplicity.

\begin{proposition}\label{prop:faces}
Every face has even length at least~$6$. Distinct faces whose lengths
sum to at most $22$ are vertex-disjoint, and the two faces incident to
any edge have lengths summing to at least $24$. If two sides of a face
are opposite distinct short faces $X$ and $Y$, then the number of
intervening sides in either cyclic direction is at least
$w(d(X))+w(d(Y))$. Moreover, for every pair of faces $F,X$ we have
\[
\begin{array}{c|rrrr}
  (d(F),d(X)) &(14,10)&(16,8)&(16,10)&(18,6)\\ \hline
  a(F,X)\ \text{at most} &5&4&6&3
\end{array}
\]
\end{proposition}

\begin{proof}
The parity and minimum length of faces come from
Lemma~\ref{lem:sector-count}.

\emph{Separation.}
Let $X$ and $F$ be distinct faces of lengths $p\le q$ with $p+q\le22$;
then $p\le 10$, and by Lemma~\ref{lem:excursion} both bound distinct
simple cycles. Suppose $X$ and $F$ share at least one vertex, and split
$\partial F$ at every visit to $X$. Each resulting piece is either an
edge of $X$ or a walk satisfying~\eqref{eq:excursion}. At least one
piece leaves $X$ because the cycles differ, and at most one can do so
since $q\le 22-p<2(18-p)$. If $X$ and $F$ meet at a single vertex, their
union is $\figeight{p}{q}$, contradicting Theorem~\ref{thm:finite}(b).
Otherwise they share a single path of length $r\ge1$, forming a theta
graph with path lengths $r,p-r,q-r$ of common parity. Because this union
has $p+q-r-1\ge 17$ vertices by Theorem~\ref{thm:finite}(a), we have
$r\le 4$, so $p-r\ge 2$ and $q-r\ge 2$. Doubling the shared path via
Lemma~\ref{lem:theta} again yields the excluded $\figeight{p}{q}$. Thus
$X$ and $F$ are vertex-disjoint; since a face of length at most $10$
bounds a simple cycle and cannot use both sides of an edge, the sum of
the lengths of the two faces across any edge is at least $24$.

\emph{Gaps.}
Any two distinct short faces $X,Y$ of lengths $p,q$ are therefore
vertex-disjoint. The intervening sides along a face between a side
opposite $X$ and a side opposite $Y$ form a walk joining $X$ to $Y$;
taking a shortest subwalk between them (with any loops erased) gives a
path of length $\ell\ge 1$ internally disjoint from both cycles.
Applying Lemma~\ref{lem:dumbbell} to the resulting $\DB(p,q,\ell)$
produces $\figeight{p+2\ell}{q}$, so Theorem~\ref{thm:finite}(b) forces
$p+2\ell+q\ge 24$, or equivalently $\ell\ge w(p)+w(q)$.

\emph{The four bounds.}
Write $p=d(X)$, $q=d(F)$ and $r=a(F,X)$. Each of the $r$ edges of $X$
used by $\partial F$ occurs there only once because $X$ occupies the
opposite band side. Suppose the stated upper bound on $r$ fails.
Splitting $\partial F$ at its visits to $X$ leaves exactly one piece $W$
outside $X$, since in all four cases
\[
                0<q-r<2(18-p),
\]
so the $r$ shared edges form a single consecutive run on $X$. For
$q\le 16$, simplicity of $\partial F$ (Lemma~\ref{lem:excursion})
implies that $W$ is a simple path with distinct endpoints.

For $q=18$ we have $p=6$ and $4\le r\le 6$. If $r=6$, then $W$ is a
closed walk of length $12$; any repeated internal vertex would leave at
most $10$ distinct internal vertices and at most $16$ vertices in
$X\cup W$, contradicting Theorem~\ref{thm:finite}(a), whereas a simple
$W$ yields the excluded $\figeight{6}{12}$. If $r\in\{4,5\}$, the
endpoints of $W$ are distinct, and any repeated vertex would permit
deleting a closed non-backtracking subwalk of length at least~$3$,
leaving a path of length at most $14-3=11$ contrary
to~\eqref{eq:excursion}; hence $W$ is again a simple path.

In every remaining case $X\cup W$ is a theta graph with path lengths
$p-r$, $r$ and $q-r$. Instead of doubling the shared run, we double the
complementary path of length $p-r$ on $X$
(Figure~\ref{fig:complementary}). Using $q-r\ge 18-p$ and $r<p$, the
admissible values of $r$ and resulting lobe lengths are as follows:

\input{complementary}

\begin{center}\small
\begin{tabular}{@{}cccl@{}}
\toprule
 $q$ & $p$ & $r$ & $(p,p+q-2r)$ in order of increasing $r$\\
\midrule
 $14$ & $10$ & $6$    & $(10,12)$\\
 $16$ &  $8$ & $5,6$  & $(8,14),\ (8,12)$\\
 $16$ & $10$ & $7,8$  & $(10,12),\ (10,10)$\\
 $18$ &  $6$ & $4,5$  & $(6,16),\ (6,14)$\\
\bottomrule
\end{tabular}
\end{center}
The three paths share the same parity, $1\le p-r\le 4$, and both
undoubled paths have length at least~$2$. Lemma~\ref{lem:theta}
therefore applies, and every resulting figure-eight contradicts
Theorem~\ref{thm:finite}(b).
\end{proof}

%% file: ribbon.tex
\begin{figure}[htbp]
\centering
\begin{tikzpicture}[font=\small,>=Stealth,
  vdot/.style={circle,fill=ink,inner sep=1.5pt}]
  \begin{scope}
    \foreach \cx/\ang in {0/125,0/235,4.7/55,4.7/-55} {
      \begin{scope}[shift={(\cx,0)},rotate=\ang]
        \fill[ink!10] (0.85,-0.22) rectangle (1.55,0.22);
        \draw[ink!75,semithick] (0.85,-0.22)--(1.55,-0.22) (0.85,0.22)--(1.55,0.22);
      \end{scope}
    }
    \draw[fill=ink!5,draw=ink!65,semithick] (0,0) circle[radius=0.88];
    \draw[fill=ink!5,draw=ink!65,semithick] (4.7,0) circle[radius=0.88];
    \fill[ink!12]
      (0.852,-0.22) .. controls (2.0,-0.22) and (2.7,0.22) .. (3.848,0.22)
      -- (3.848,-0.22) .. controls (2.7,-0.22) and (2.0,0.22) .. (0.852,0.22) -- cycle;
    \draw[ink,line width=.95pt]
      (0.852,-0.22) .. controls (2.0,-0.22) and (2.7,0.22) .. (3.848,0.22);
    \draw[white,line width=3.8pt]
      (1.85,0.16) .. controls (2.25,0.06) and (2.45,-0.06) .. (2.85,-0.16);
    \draw[sea,line width=1.35pt]
      ({110.52}:0.88) ++(125:0.70) -- ({110.52}:0.88)
      arc[start angle=110.52,end angle=14.48,radius=0.88]
      .. controls (2.0,0.22) and (2.7,-0.22) .. (3.848,-0.22)
      arc[start angle=194.48,end angle=290.52,radius=0.88]
      -- ++({-55}:0.70);
    \draw[sea,line width=1.35pt,->] (65:0.88) arc[start angle=65,end angle=55,radius=0.88];
    \draw[sea,line width=1.35pt,->] (2.25,0.04)--(2.48,-0.05);
    \draw[sea,line width=1.35pt,->] (4.7,0) ++(240:0.88) arc[start angle=240,end angle=250,radius=0.88];
    \node[ink] at (0,0) {$u$};
    \node[ink] at (4.7,0) {$v$};
    \node[font=\footnotesize,sea,above right] at (0.42,0.82) {sector};
    \node[font=\footnotesize,sea,above] at (1.55,0.28) {left};
    \node[font=\footnotesize,sea,below] at (3.22,-0.28) {right};
    \node[font=\footnotesize,black!75] at (2.35,-1.72) {half-twisted band and facial walk};
  \end{scope}

  \begin{scope}[shift={(9.65cm,0)}]
    \draw[fill=ink!3,draw=black!48,thin] (0,0) circle[radius=1.22];
    \draw[ink,line width=1.15pt] (180:1.92)--(0,0)--(-40:1.92);
    \draw[ink,line width=1.15pt,->] (180:1.92)--(180:1.38);
    \draw[ink,line width=1.15pt,->] (0,0)--(-40:1.58);
    \node[ink,left] at (180:1.92) {$C$};
    \draw[ink!75,line width=.9pt,densely dashed] (0,0)--(118:1.78) node[above] {\footnotesize $A$};
    \draw[ink!75,line width=.9pt,densely dashed] (0,0)--(46:1.78) node[above right=-1pt] {\footnotesize $A$};
    \draw[black!35,thin] (0,0)--(-122:1.68);
    \draw[sea,line width=1.15pt]
      (-1.92,0.22) -- (-1.037,0.22)
      arc[start angle=168.02,end angle=-28.02,radius=1.06]
      -- ++(-40:0.86);
    \draw[sea,line width=1.15pt,->] (-1.92,0.22)--(-1.45,0.22);
    \draw[sea,line width=1.15pt,->] (82:1.06) arc[start angle=82,end angle=72,radius=1.06];
    \fill[sea] (118:1.06) circle(1.6pt) (46:1.06) circle(1.6pt);
    \node[vdot,label={[xshift=2pt,yshift=1pt]below left:$v$}] at (0,0) {};
    \node[sea,font=\footnotesize,right] at (1.16,0.16) {left offset};
    \node[font=\footnotesize,black!75] at (0,-1.72) {crossing count $N$ in a vertex disk};
  \end{scope}
\end{tikzpicture}
\caption{Left: two vertex disks joined by a half-twisted band; a facial
walk (highlighted) alternates sectors and long sides, passing from the
left side at $u$ to the right side at $v$. Right: the left-offset copy
of an oriented cycle $C$ in the proof of Lemma~\ref{lem:sector-count},
following the rim clockwise inside the disk and crossing each
intervening ray of $A$ once.}
\label{fig:ribbon}
\end{figure}
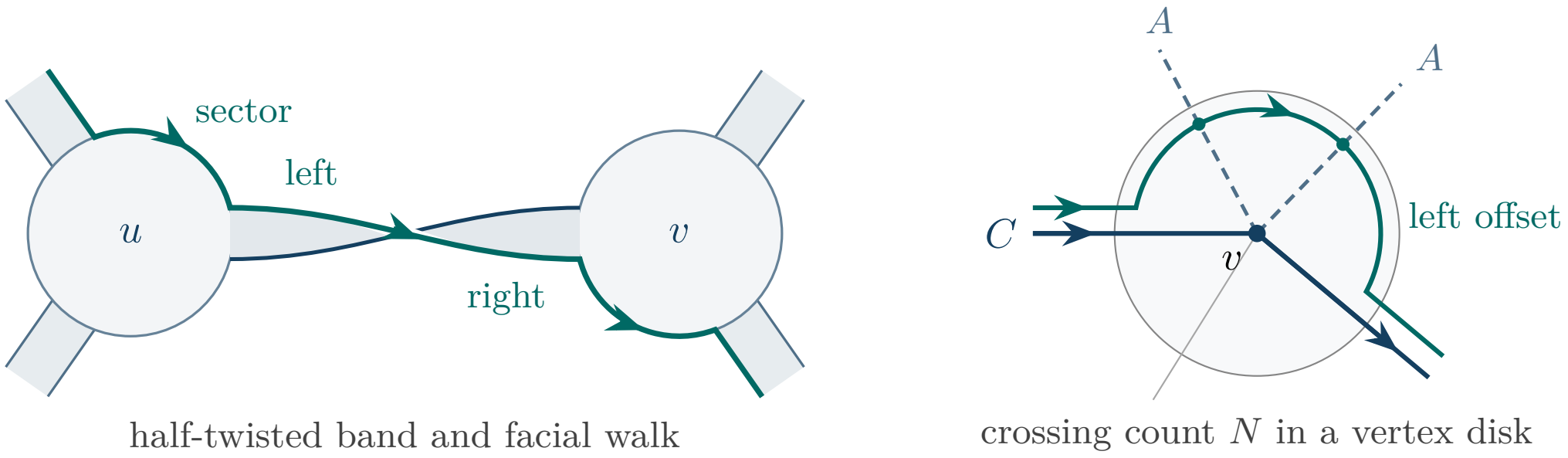

%% file: complementary.tex
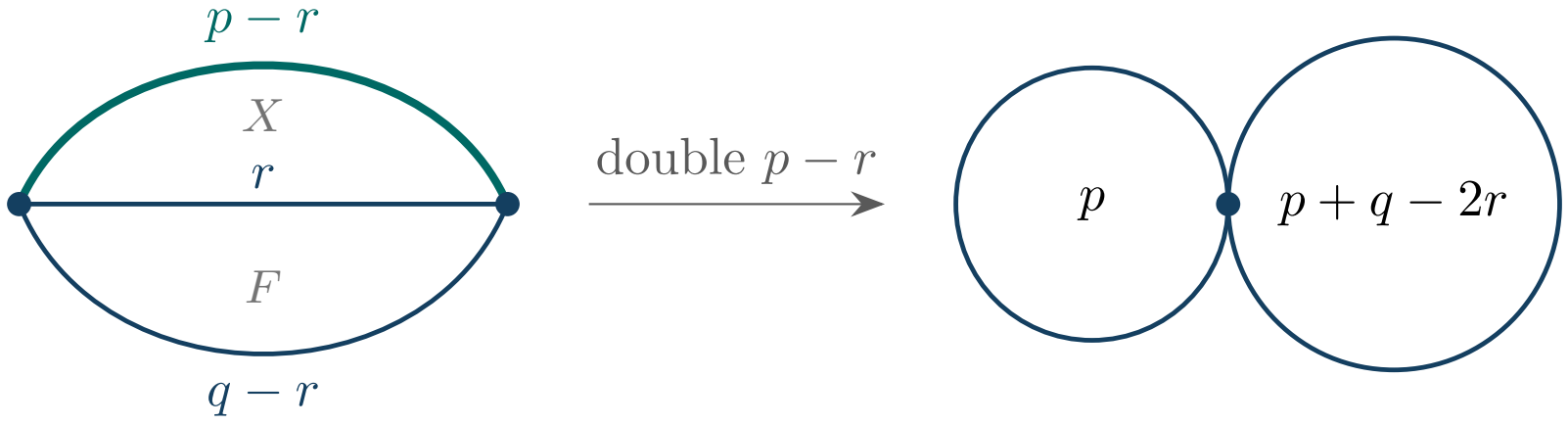
\begin{figure}[htbp]
\centering
\begin{tikzpicture}[x=1cm,y=1cm,every node/.style={font=\small},
  edge/.style={line width=.9pt,ink},focus/.style={line width=1.55pt,sea},
  tip/.style={circle,fill=ink,inner sep=1.65pt},
  arr/.style={-{Stealth[length=2.3mm]},thin,black!65}]
  \draw[focus] (0,0) .. controls (0.55,1.25) and (2.75,1.25) .. (3.3,0)
    node[pos=.5,above] {$p-r$};
  \draw[edge] (0,0) -- node[above=-1pt] {$r$} (3.3,0);
  \draw[edge] (0,0) .. controls (0.55,-1.35) and (2.75,-1.35) .. (3.3,0)
    node[pos=.5,below] {$q-r$};
  \node[font=\footnotesize,black!55] at (1.65,0.60) {$X$};
  \node[font=\footnotesize,black!55] at (1.65,-0.56) {$F$};
  \node[tip] at (0,0) {}; \node[tip] at (3.3,0) {};
  \draw[arr] (3.85,0) -- node[above] {double $p-r$} (5.85,0);
  \draw[edge] (7.25,0) circle (0.92);
  \draw[edge] (9.29,0) circle (1.12);
  \node[tip] at (8.17,0) {};
  \node at (7.25,0) {$p$};
  \node at (9.29,0) {$p+q-2r$};
\end{tikzpicture}
\caption{Doubling the complementary path of length $p-r$ on $X$ in the
theta graph formed by $X$ and $F$ produces $\figeight{p}{p+q-2r}$,
reducing the second cycle length whenever $r>p/2$.}
\label{fig:complementary}
\end{figure}

%% file: charge.tex
\subsection{Discharging}\label{sec:charge}

Assign to each face $F$ an initial charge of $d(F)-12$. Across every
band side opposite a short face of length $s\in\{6,8,10\}$, transfer
$(12-s)/s$ units of charge to that short face, namely $1$, $1/2$ and
$1/5$ for $s=6,8,10$, respectively. By Proposition~\ref{prop:faces},
only faces of length at least $14$ send charge, every short face
finishes with charge zero, and every $12$-face retains its initial
charge of zero (Figure~\ref{fig:charges}).

\input{transfers}

Fix a face $F$ of length $d\ge 14$, and label each side of $F$ opposite
a short face by that short face. Let $h,o,t$ count the sides of $F$
labelled by hexagons, octagons and decagons, respectively, and let
$k_6,k_8,k_{10}$ be the corresponding numbers of distinct labels. Since
each side of a short face is opposite at most one side of $F$, we have
$h\le 6k_6$, $o\le 8k_8$ and $t\le 10k_{10}$.

\begin{lemma}\label{lem:gap}
If at least two distinct short-face labels occur around $F$, then
\[
            h+o+t+6k_6+4k_8+2k_{10}\le d .
\]
\end{lemma}
\begin{proof}
Traverse the labelled sides of $F$ in cyclic order, skipping unlabelled
sides. At each transition from a label $X$ to a different label $Y$,
Proposition~\ref{prop:faces} guarantees at least $w(d(X))+w(d(Y))$
unlabelled sides in the intervening interval, and these intervals are
pairwise disjoint. Because every distinct label is exited at least once
and entered at least once, summing over all transitions counts at least
$2w(d(X))$ unlabelled sides for each distinct label $X$, giving
$6k_6+4k_8+2k_{10}$ unlabelled sides in addition to the $h+o+t$ labelled
sides.
\end{proof}

\Needspace{6\baselineskip}
\begin{lemma}\label{lem:loss}
The total charge $L=h+o/2+t/5$ sent by $F$ satisfies $L\le d-12$.
\end{lemma}
\begin{proof}
If $d=14$, only decagons can occur by Proposition~\ref{prop:faces}. A
single decagon contributes $t\le 5$ sides, whereas at least two distinct
decagons give $t\le 14-4=10$ by Lemma~\ref{lem:gap}; in either case
$L=t/5\le 2=d-12$.

If $d=16$, no hexagons can occur. With no octagons we have
$L\le 16/5<4$. With one octagon, Proposition~\ref{prop:faces} gives
$o\le 4$; if a decagon also appears then Lemma~\ref{lem:gap} yields
$o+t\le 10$ and $L\le 4/2+6/5<4$. With at least two octagons,
Lemma~\ref{lem:gap} gives $o+t\le 8$ and hence $L\le 8/2=4$.

Suppose now that $d\ge 18$. A single short face receives at most
$\max(6,4,2)=6\le d-12$, so we may assume at least two distinct labels
occur and set $B=6k_6+4k_8+2k_{10}$. Whenever $B\ge 12$ (which
includes all cases with $k_6\ge 2$), Lemma~\ref{lem:gap} gives
$L\le h+o+t\le d-12$.

If $k_6=0$ and $k_8\le 1$, then $o\le 8$ and $o+t\le d$, so
\[
             L=\frac{o+t}{5}+\frac{3o}{10}
                 \le\frac{d+12}{5}\le d-12 ,
\]
while if $k_6=0$ and $k_8\ge 2$, then $B\ge 8$ yields
$L\le(o+t)/2\le(d-8)/2\le d-12$.

Finally, suppose $k_6=1$ and $B<12$. Then $B\ge 10$ if $k_8\ge 1$,
whereas $B\ge 8$ and $o=0$ if $k_8=0$, giving
\[
 L\le
 \begin{cases}
     (d-10+h)/2 &\text{if } k_8\ge 1,\\
     (d-8+4h)/5 &\text{if } k_8=0 .
 \end{cases}
\]
For $d=18$, Proposition~\ref{prop:faces} gives $h\le 3$, yielding at
most $11/2$ and $22/5$ (both less than $6$), whereas for $d\ge 20$
substituting $h\le 6$ gives $(d-4)/2$ and $(d+16)/5$, both at most
$d-12$.
\end{proof}

\begin{proposition}\label{prop:count}
In the parity embedding of Section~\ref{sec:faces} we have $2m\ge 12f$,
and hence
\[
                         m\le\frac65(n-\chi).
\]
\end{proposition}
\begin{proof}
Every face of length at most $12$ finishes with charge zero, and every
longer face finishes with nonnegative charge by Lemma~\ref{lem:loss}.
Since discharging preserves total charge, Lemma~\ref{lem:sector-count}
yields
\[
            0\le 2m-12f=2m-12(m-n+\chi),
            \qquad 5m\le6(n-\chi). \qedhere
\]
\end{proof}

\begin{proof}[Proof of Theorem~\ref{thm:main}]
Because restricting a thrackle drawing to any subgraph preserves the
thrackle condition, Lemma~\ref{lem:reduction} applies both to the class
of thrackleable graphs and to its bipartite subclass.
Proposition~\ref{prop:count} supplies the hypothesis of
Lemma~\ref{lem:reduction} with $b=6$ in general (since $\chi\ge 1$) and
$b=12$ in the bipartite case ($\chi=2$), establishing all three bounds.
\end{proof}

\subsection{Sharpness of the face inequalities}\label{sec:limit}

\begin{proposition}\label{prop:sharp}
There exist finite connected bipartite plane graphs of minimum degree at
least~$2$ satisfying both graph exclusions of Theorem~\ref{thm:finite},
the identities of Lemma~\ref{lem:sector-count}, and all face
inequalities of Proposition~\ref{prop:faces}, for which $m/n\to 6/5$.
\end{proposition}

\begin{proof}
Following Houlberg \cite{Houlberg}, take a $k\times k$ rhombus of cells
in the regular hexagonal tiling, with cell centres indexed by two
neighbouring directions of the triangular lattice, and subdivide every
edge once (Figure~\ref{fig:grid}). The resulting plane graph is
connected and bipartite (with original and subdividing vertices forming
the two parts) and has degrees~$2$ and~$3$ for $k\ge 2$. Every bounded
face has length~$12$ and the outer face has length at least~$12$, so all
conditions of Proposition~\ref{prop:faces} hold vacuously with no short
faces.

\input{grid}

Before subdivision, the $k^2$ hexagonal cells share
$2k(k-1)+(k-1)^2$ interior edges along the three lattice directions,
leaving $6k^2-(2k(k-1)+(k-1)^2)=3k^2+4k-1$ edges. The first row of $k$
cells has $6+4(k-1)$ vertices; in each subsequent row, the first cell
shares one edge with the previous row (adding $4$ vertices) and each
remaining cell shares three consecutive edges with earlier cells (adding
$2$ vertices), giving $2k^2+4k$ vertices in total. After subdividing
every edge once,
\[
      n=5k^2+8k-1,\qquad m=6k^2+8k-2,\qquad f=k^2+1,
\]
which satisfy $n-m+f=2$, $\sum_F d(F)=2m$, and $m/n\to 6/5$.

It remains to verify the graph exclusions of Theorem~\ref{thm:finite}.
The original hexagonal tiling is bipartite (the two parts correspond to
the two opposite triples of edge directions) and has no $4$-cycle: at
each step of a closed walk the edge direction turns by $\pm 60^\circ$,
and four turns summing to a multiple of $360^\circ$ must consist of two
left and two right turns, keeping all four edge vectors within a
$120^\circ$ arc so that they cannot sum to zero. Hence every cycle in
the original tiling has length at least~$6$, and after subdivision every
cycle has length at least~$12$. Consequently, any figure-eight or
dumbbell has cycle lengths summing to at least~$24$, while any theta
graph has twice its edge count equal to the sum of its three cycle
lengths and therefore has at least $18$ edges. By the spanning-tree
reduction in Proposition~\ref{prop:h16}, no graph excluded by
Theorem~\ref{thm:finite} can occur as a subgraph.
\end{proof}

Two adjacent subdivided cells form $\Theta(2,10,10)$, whose shared path
doubles to $\figeight{12}{12}$, just beyond our cutoff of $22$. The
proposition shows only that the face and graph restrictions used in
Section~\ref{sec:bound} cannot push the constant below $6/5$; it makes
no claim of thrackleability.

%% file: transfers.tex
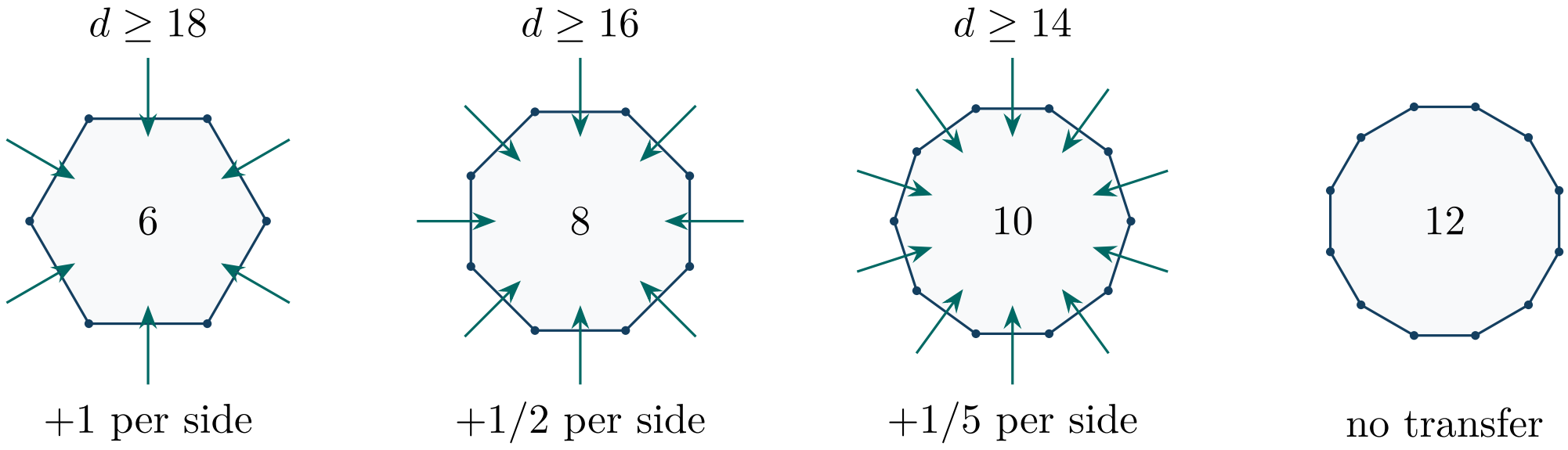
\begin{figure}[htbp]
\centering
\begin{tikzpicture}[font=\small,>=Stealth]
  \foreach \s/\x/\rate/\opp in {6/0/1/18,8/3.65/{1/2}/16,10/7.3/{1/5}/14,12/10.95/0/12} {
    \begin{scope}[shift={(\x,0)}]
      \draw[ink,semithick,fill=ink!3]
        ({90+180/\s}:1) \foreach \i in {1,...,\s} {--({90+180/\s+360*\i/\s}:1)} -- cycle;
      \node at (0,0) {$\s$};
      \foreach \i in {1,...,\s} {
        \pgfmathsetmacro{\a}{90+180/\s+360*\i/\s}
        \fill[ink] (\a:1) circle(1.05pt);
        \ifnum\s<12
          \draw[sea,semithick,->] ({\a-180/\s}:1.38)--({\a-180/\s}:.71);
        \fi
      }
      \ifnum\s<12
        \node at (0,1.66) {$d\ge\opp$};
        \node at (0,-1.7) {$+\rate$ per side};
      \else
        \node at (0,-1.7) {no transfer};
      \fi
    \end{scope}
  }
\end{tikzpicture}
\caption{Charge received by faces of length at most $12$. Above each
short face is the minimum length of a face across one of its sides.
Each short face receives exactly its deficit.}\label{fig:charges}
\end{figure}

%% file: grid.tex
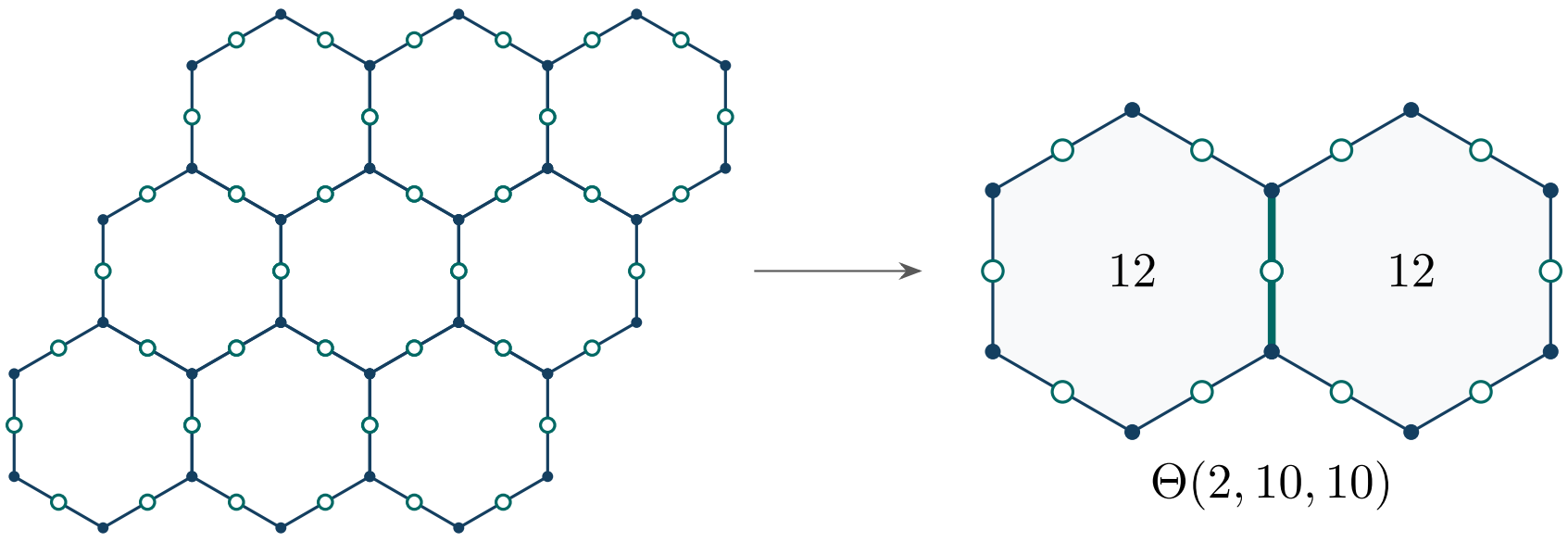
\begin{figure}[htbp]
\centering
\begin{tikzpicture}[font=\small,>=Stealth]
  \foreach \i in {0,1,2} {
    \foreach \j in {0,1,2} {
      \begin{scope}[shift={({1.27*\i+.635*\j},{1.09985*\j})}]
        \draw[ink,semithick] (30:.73323) \foreach \v in {1,...,5}
          {--({30+60*\v}:.73323)} --cycle;
        \foreach \v in {0,...,5} {
          \fill[ink] ({30+60*\v}:.73323) circle(1.12pt);
          \draw[sea,fill=white,semithick] ({60*\v}:.635) circle(1.45pt);
        }
      \end{scope}
    }
  }
  \draw[->,black!65] (4.65,1.1)--(5.85,1.1);
  \begin{scope}[shift={(7.35,1.1)}]
    \foreach \x in {0,1.99186} {
      \begin{scope}[shift={(\x,0)}]
        \draw[ink,semithick,fill=ink!3] (30:1.15)
          \foreach \v in {1,...,5} {--({30+60*\v}:1.15)} --cycle;
        \node at (0,0) {$12$};
      \end{scope}
    }
    \draw[sea,line width=1.6pt] (.99593,-.575)--(.99593,.575);
    \foreach \x in {0,1.99186} {
      \begin{scope}[shift={(\x,0)}]
        \foreach \v in {0,...,5} {
          \fill[ink] ({30+60*\v}:1.15) circle(1.6pt);
          \draw[sea,fill=white,semithick] ({60*\v}:.99593) circle(2.1pt);
        }
      \end{scope}
    }
    \node at (.99593,-1.53) {$\Theta(2,10,10)$};
  \end{scope}
\end{tikzpicture}
\caption{The once-subdivided hexagonal grid for $k=3$ and two adjacent
cells. Open dots denote the inserted vertices. The common side of the
two original hexagons becomes a path of length two.}\label{fig:grid}
\end{figure}

%% file: open.tex
\section{Concluding remarks and open problems}\label{sec:open}

Both the $5/4$ bound of \cite{Fil} and Theorem~\ref{thm:main} start from
the same sixteen-vertex verification, differing in the average face
length forced in a connected graph of minimum degree at least~$2$ with
$m>n$. Table~\ref{tab:comparison} summarizes the comparison together
with the path lengths replacing the three edge directions of the
hexagonal tiling in the corresponding sharpness grids.

\begin{table}[htbp]
\centering
\begin{tabular}{@{}lccc@{}}
\toprule
Finite input & Mean face length & Coefficient & Grid lengths\\
\midrule
Theorem~\ref{thm:finite}(a) only \cite{Fil} & $10$ & $5/4$ & $(1,2,2)$\\
Theorem~\ref{thm:finite}(a) and (b) & $12$ & $6/5$ & $(2,2,2)$\\
\bottomrule
\end{tabular}
\caption{Two discharging arguments and the subdivided hexagonal grids
attaining their limiting densities under the respective graph and face
restrictions.}
\label{tab:comparison}
\end{table}

The contrast is already visible in two adjacent cells of the first grid,
which form $\Theta(2,8,8)$ (the graph excluded by Song \cite{Song}),
whose shared path of length~$2$ doubles to $\figeight{10}{10}$, excluded
by Theorem~\ref{thm:finite}(b). In the second grid, the same doubling
produces $\figeight{12}{12}$. This points to three natural questions.

\begin{enumerate}
\item \emph{Two dodecagons.} Can one exclude $\figeight{12}{12}$ by a
structural argument? Doing so would forbid any two distinct $12$-faces
from sharing an edge: both bound simple cycles by
Lemma~\ref{lem:excursion}, and if they share an edge then at most $11$
edges of the second cycle lie outside the first, so by
Lemma~\ref{lem:excursion} (\eqref{eq:excursion}, with $b\ge 6$) there is
a single excursion outside the first cycle; the two cycles thus share a
path of length $1\le r\le 6$, which doubles to $\figeight{12}{12}$ by
Lemma~\ref{lem:theta}.

\item \emph{Beyond average face length twelve.} Which additional
restrictions on short faces and their neighbours force
$2m\ge(12+\varepsilon)f$ for some absolute constant $\varepsilon>0$?
Forbidding adjacent $12$-faces eliminates the sharpness examples of
Proposition~\ref{prop:sharp}, though controlling maps with many faces of
length~$6$, $8$ or~$10$ remains to be analysed.

\item \emph{A uniform combinatorial obstruction.} The smallest even
pairs beyond Theorem~\ref{thm:finite}(b) are $(6,18)$, $(8,16)$,
$(10,14)$ and $(12,12)$. Do Conditions~\textup{(T)} and~\textup{(K)}
alone rule out every abstract pattern on $\figeight{s}{t}$ with touching
rotation for arbitrary even lobe lengths $s,t\ge 6$? A positive answer
would provide an obstruction expressed purely in terms of crossing
orders and signs.
\end{enumerate}

%% file: replay.tex
\section*{Code and data}

The companion archive \texttt{six-fifths-verification.zip} contains the
Lean~4.33.1 sources \cite{Lean}, build instructions for the three Lean
projects, an independent graph enumeration, and the run records for
Section~\ref{sec:finite}, allowing all records and generated formulae to
be audited without downloading the large proof streams.

From the extracted directory, running \texttt{python3 replay.py audit}
verifies the file manifest, matches all $488$ verdicts against the
enumerated graphs and recorded hashes, and checks the records underlying
Table~\ref{tab:eight} (six instances deferred in the first
order-sixteen log are recorded separately in a second log). A
cryptographic digest identifies a byte stream, but cannot by itself
certify unsatisfiability.

The binaries \texttt{cases} and \texttt{formula} enumerate the instances
of Proposition~\ref{prop:h16} and emit their DIMACS formulae. For the
eight figure-eights, once \texttt{compactstreamcheck} is built,
\texttt{python3 replay.py dump} checks all eight regenerated formulae
against their recorded SHA-256 digests from the DIMACS header onward.

The original refutations through $15$ vertices are deposited in the
\href{https://doi.org/10.5281/zenodo.24712139}{certificate archive for
the earlier paper} \cite{Fil}; those runs used CaDiCaL \cite{Cadical}
via PySAT \cite{PySAT} with LRAT conversion \cite{LRAT} by DRAT-trim
\cite{DRATtrim}. At order~$16$, only the digests and run transcripts of
the streamed proofs were retained, so re-verifying those instances
requires generating fresh refutations.

\Needspace{15\baselineskip}
The eight compressed LRAT files for Table~\ref{tab:eight} form a
separate data set.
\begin{center}\doi{10.5281/zenodo.25576738}\end{center}

They total $49\,125\,902\,410$ bytes compressed and $92\,037\,047\,536$
bytes uncompressed, with checksums for both forms provided in the
companion archive. Because the checker takes half-lengths of the two
cycles as arguments, $\figeight{6}{12}$ can be re-verified by either of
the following commands:
\begin{quote}\ttfamily
python3 replay.py check 3 6 full\_6\_12.lrat\\
python3 replay.py regenerate 3 6 run-6-12
\end{quote}
The first command checks the digest of the archived uncompressed proof
and runs the checker, whereas the second writes the formula, invokes
CaDiCaL with \texttt{-{}-lrat} and checks the newly produced proof
(which may differ byte-for-byte from the archived stream). In either
mode, the decisive step is the checker's verified derivation of the
empty clause from its internally generated formula.

\Needspace{11\baselineskip}
\section*{Acknowledgements}
The author gratefully acknowledges the AI systems Astra (OpenAI),
Fable (Anthropic), Neon (Google) and Codex (OpenAI) for extensive
assistance throughout this project. Their contributions included
exploring the problem, developing the SAT encoders and streaming
checkers, formalizing proofs in Lean~4, deriving the discharging and
sharpness arguments, critically reviewing the proofs, checking the
literature, drafting the manuscript and preparing the verification
material. The author takes full responsibility for the mathematical
statements, proofs, formal specifications and verification records
presented in this paper.